\documentclass[11pt,a4paper,reqno]{amsart}
\usepackage[T1]{fontenc}
\usepackage{lmodern}
\usepackage{graphicx,xcolor}
\usepackage{amsmath,amssymb,amsthm}
\usepackage{mathtools}
\mathtoolsset{showonlyrefs}
\usepackage[margin=29mm,top=29mm,bottom=30mm,headheight=14pt]{geometry}
\usepackage[hidelinks]{hyperref}
\hypersetup{pdftitle={Polynomial growth and unbounded harmonic frequency in dimension five},
  pdfauthor={David Kalaj and Darko Mitrovi\'c},
  pdfsubject={Harmonic functions of polynomial growth on manifolds of positive Ricci curvature}}

\newtheorem{theorem}{Theorem}
\newtheorem{corollary}[theorem]{Corollary}
\newcommand{\R}{\mathbb R}
\newcommand{\dd}{\,\mathrm d}
\DeclareMathOperator{\diver}{div}
\newcommand{\Sph}{\mathbb S}
\newcommand{\F}{\mathcal F}
\newcommand{\Green}{\mathcal G}
\newcommand{\gbar}{\bar g}
\DeclareMathOperator{\Ric}{Ric}
\DeclareMathOperator{\vol}{vol}
\newcommand{\ax}[1]{\href{https://arxiv.org/abs/#1}{arXiv:#1}}

\allowdisplaybreaks[1]
\title[Polynomial growth and unbounded harmonic frequency]{Polynomial growth and unbounded harmonic\\
frequency in dimension five}
\author[D. Kalaj]{David Kalaj}
\address[D. Kalaj]{Faculty of Natural Sciences and Mathematics, University of Montenegro,\newline
81000 Podgorica, Montenegro}
\email{davidk@ucg.ac.me}
\author[D. Mitrovi\'c]{Darko Mitrovi\'c}
\address[D. Mitrovi\'c]{Faculty of Natural Sciences and Mathematics, University of Montenegro,\newline
81000 Podgorica, Montenegro}
\email{darkom@ucg.ac.me}
\date{}
\subjclass[2020]{Primary 53C21; Secondary 31C12, 58J05}
\keywords{Harmonic function, polynomial growth, frequency function, Ricci curvature,
tangent cone at infinity, unique continuation}

\begin{document}

\begin{abstract}
We construct a smooth complete metric on $\R^3\times\Sph^2$ with
positive Ricci curvature, Euclidean volume growth and quadratic
curvature decay. On this manifold we construct a harmonic function
of polynomial growth whose frequency is unbounded even though its
growth order exists. The construction transfers harmonic modes
between two spherical factors, allowing a mode of lower degree
to overtake one of higher degree. The frequency is uniformly
bounded on a sequence of intervals $[s_j,2s_j]$ with $s_j\to\infty$, although
its supremum on $(0,s_j]$ tends to infinity. This gives a
counterexample to both parts of the Colding--Minicozzi frequency
conjecture.
\end{abstract}

\maketitle

\section{Introduction}

In polar coordinates, consider the planar harmonic function
\begin{equation}\label{eq:planar-mode}
 u_k(r,\theta)=r^k\cos(k\theta),\qquad k=1,2,\ldots.
\end{equation}
On every circle centred at the origin, $u_k$ completes $k$ full
oscillations. The same integer determines
the growth of its amplitude, since
\[
 \max_{|x|=r}|u_k(x)|=r^k.
\]
Thus the angular frequency and the order of growth coincide.

There is also a physical way to measure $k$. On a homogeneous
conducting disc of unit radius and unit conductivity, the boundary
voltage $\cos(k\theta)$ produces the electric potential $u_k$.
The power dissipated as heat (Joule heating) is the Dirichlet
energy of this potential (cf.~\cite{Calderon}),
\begin{equation}\label{eq:power}
 \mathcal P_k=\int_{B_1}|\nabla u_k|^2\dd x=\pi k.
\end{equation}
The amplitude of the boundary voltage is the same for every $k$,
yet the power needed to maintain it increases linearly with $k$.

How much of this relation between oscillation and growth survives
when several frequencies are present? The connection between the
number of sign changes of a planar harmonic function on a circle and
its growth on concentric discs was studied as early as
1934~\cite{Gelfond} (see also~\cite[formula~(1.7)]{NPS}).
Almgren's frequency function gives another way to quantify this
connection~\cite[Theorem~1.1 and equations~(1.3)--(1.4)]{Lin}.
It measures the logarithmic rate of growth of the root mean square
of the function on concentric spheres.

For an entire harmonic function on Euclidean space, a polynomial
growth bound of order $d$ forces
the frequency to be at most $d$ at \emph{every} radius. The same
bound holds for harmonic functions on metric cones with smooth
compact cross-sections when the spheres are centred at the
vertex~\cite[Lemma~1.29]{CM}.
We show that on a complete Riemannian manifold with positive Ricci
curvature and Euclidean volume growth, a harmonic function can have
a well-defined finite order of growth and still have unbounded
frequency. Theorem~\ref{thm} and Corollary~\ref{cor:frequency}
give negative answers to the two questions of Colding and
Minicozzi posed in~\cite{CM97c} and formulated
in~\cite[Conjecture~1.3]{XuG}.

We have aimed to make the paper as self-contained as possible.
Starting with Fourier series on circles, we explain the definition
of frequency and derive the identities used in the proof.
We give the curvature and cutoff estimates in detail.
Readers familiar with the frequency function may go directly
to Theorem~\ref{thm} and the outline of the construction in
Section~\ref{sec:idea}.

\subsection{Harmonic functions and frequency in Euclidean space}

\subsubsection*{The contribution of each Fourier mode}
Let us first see how to assign a frequency to a sum of modes.
For simplicity, consider a planar harmonic function with only
sine terms in its Fourier expansion,
\[
 u(r,\theta)=\sum_{k=1}^{\infty}a_k r^k\sin(k\theta),
\]
where the factor $r^k$ is forced by harmonicity and regularity
at the origin. If $a_k$ is the only nonzero coefficient, the
angular frequency is $k$ regardless of the size of $a_k$.
With two or more modes, their relative amplitudes depend on $r$.
For example, consider
\[
 u(r,\theta)=r\sin\theta+r^3\sin(3\theta).
\]
The amplitude of the third mode relative to the first is $r^2$.
Thus the first mode dominates near the origin and the third
dominates at large radii.

To measure the contribution of each mode, we use the squared
$L^2$ norm with respect to the angular variable. Orthogonality
gives
\[
 I(r):=\int_0^{2\pi}u(r,\theta)^2\dd\theta
      =\pi\sum_{k=1}^{\infty}a_k^2r^{2k}.
\]
The $k$th mode accounts for a fraction $\pi a_k^2r^{2k}/I(r)$
of the squared norm. These fractions sum to one, so we use them
as weights in averaging the individual frequencies $k$,
\begin{equation}\label{eq:fourier}
 \F(r)=
 \sum_{k=1}^{\infty}k\,\frac{\pi a_k^2r^{2k}}{I(r)}
 =\frac{\displaystyle\sum_{k=1}^{\infty} k a_k^2r^{2k}}
       {\displaystyle\sum_{k=1}^{\infty} a_k^2r^{2k}}.
\end{equation}
For the two modes in our example this gives
\[
 \F(r)=\frac{r^2+3r^6}{r^2+r^6}
      =\frac{1+3r^4}{1+r^4},
\]
and hence
\[
 \lim_{r\to0}\F(r)=1,\qquad
 \F(1)=2,\qquad
 \lim_{r\to\infty}\F(r)=3.
\]
At $r=1$ the two modes contribute equally. Their average frequency
is two, even though no mode of frequency two occurs in the expansion.

\subsubsection*{Frequency as a rate of growth}
There is a second reason why the integer $k$ appears in this
average. Differentiating $I$ with respect to $r$ gives
\[
 I'(r)=\frac{2\pi}{r}
       \sum_{k=1}^{\infty}k a_k^2r^{2k},
\]
so that
\[
 \F(r)=\frac{rI'(r)}{2I(r)}
      =\frac{\mathrm d\log\sqrt{I(r)}}{\mathrm d\log r}.
\]
The average angular frequency is therefore the logarithmic
growth rate of the $L^2$ norm. The factor $1/2$ appears
because $I$ is the \emph{square} of this norm. For the function
$u_k(r,\theta)=r^k\cos(k\theta)$ from~\eqref{eq:planar-mode},
\[
 I(r)=\int_0^{2\pi}r^{2k}\cos^2(k\theta)\dd\theta
     =\pi r^{2k},
\]
and we recover its angular frequency,
\[
 \F(r)=k.
\]

\subsubsection*{From circles to spheres}
Let $u$ be a nonconstant real harmonic function on $\R^n$, so that
$\Delta u=\sum_{i=1}^n\partial_{x_i x_i}u=0$. We set
\begin{equation}\label{eq:sphere-I}
 I(r)=r^{1-n}\int_{\partial B_r(0)}u^2\dd A
     =\int_{\Sph^{n-1}}u(r\omega)^2\dd\omega.
\end{equation}
The factor $r^{1-n}$ compensates for the increase in surface
area as $r$ grows. Thus $\sqrt{I(r)}$ agrees, up to a constant
independent of $r$, with the root mean square of $u$ on the
sphere of radius $r$.

The analogues of the trigonometric functions are the spherical
harmonics $Y_k$ of degree $k$, which satisfy
\begin{equation}\label{eq:sphere-spectrum}
 -\Delta_{\Sph^{n-1}}Y_k=k(k+n-2)Y_k.
\end{equation}
To see why the radial factor is again $r^k$, write the Euclidean
Laplacian in polar coordinates,
\[
 \Delta=\partial_{rr}+\frac{n-1}{r}\partial_r
             +\frac1{r^2}\Delta_{\Sph^{n-1}}.
\]
Projecting $\Delta u=0$ onto a spherical harmonic of degree $k$
shows that the corresponding radial coefficient $v_k$ satisfies
\[
 r^2v_k''+(n-1)rv_k'-k(k+n-2)v_k=0.
\]
Regularity at the origin selects the solution $v_k(r)=C_k r^k$.
Absorbing the constants into the spherical harmonics and collecting
all terms of the same degree, we obtain the expansion
\begin{equation}\label{eq:expansion}
 u(r\omega)=\sum_{k=0}^{\infty}r^kY_k(\omega),
\end{equation}
where $Y_k$ now denotes the full component of degree $k$ on the
unit sphere. Orthogonality of different degrees gives
\begin{equation}\label{eq:sphere-weights}
 I(r)=\sum_{k=0}^{\infty}c_k r^{2k},
 \qquad
 c_k=\int_{\Sph^{n-1}}Y_k(\omega)^2\dd\omega.
\end{equation}
As in the planar formula~\eqref{eq:fourier}, the logarithmic growth rate of $\sqrt{I}$ is a
weighted average of the degrees,
\begin{equation}\label{eq:euclidean-F}
 \F(r)=\frac{rI'(r)}{2I(r)}
      =\frac{\displaystyle\sum_{k=0}^{\infty}
                     k c_k r^{2k}}
             {\displaystyle\sum_{k=0}^{\infty}
                     c_k r^{2k}}.
\end{equation}

For example, compare the planar function
$r\cos\theta+r^2\cos(2\theta)$ with
$rY_1(\omega)+r^2Y_2(\omega)$, where $Y_1,Y_2$ are
$L^2$-normalized spherical harmonics of degrees one and two.
The respective values of $I(r)$ are $\pi(r^2+r^4)$ and $r^2+r^4$.
In both cases
\[
 \F(r)=\frac{1+2r^2}{1+r^2}.
\]
The frequency increases from one to two because the ratio of the
second contribution to the first is $r^4/r^2=r^2$. Once the second
mode dominates, the first can never regain dominance as $r$ increases.

\subsubsection*{Polynomial growth and monotonicity}
Suppose that $|u(x)|\le C(1+|x|)^d$ for some finite $d$.
Since all the terms in~\eqref{eq:sphere-weights} are nonnegative,
\[
 0\le c_k r^{2k}\le I(r)\le C'(1+r)^{2d}
 \qquad\text{for every } k.
\]
Dividing by $r^{2k}$ and letting $r\to\infty$ gives $c_k=0$
whenever $k>d$. Thus the expansion~\eqref{eq:expansion}
terminates and $u$ is a harmonic polynomial.

Let $N$ be its degree, so $c_N>0$ and $N\le d$.
Differentiating the quotient in~\eqref{eq:euclidean-F} gives
\begin{equation}\label{eq:variance}
 \frac r2\F'(r)
 =\frac{\displaystyle\sum_{k=0}^N k^2c_kr^{2k}}{I(r)}-\F(r)^2
 =\frac{\displaystyle\sum_{k=0}^N (k-\F(r))^2c_kr^{2k}}{I(r)}
 \ge0.
\end{equation}
The last expression is the weighted variance of the degrees about
their mean $\F(r)$. Thus the frequency is nondecreasing. Since the
terms of highest degree dominate the numerator and denominator
in~\eqref{eq:euclidean-F} as $r\to\infty$, we obtain
\begin{equation}\label{eq:euclidean-bound}
 \F(r)\le\lim_{s\to\infty}\F(s)=N\le d.
\end{equation}
Translating the centre of the spheres may change the lower-degree
terms but leaves the highest homogeneous part unchanged. The same
argument therefore gives monotonicity and the same limit $N$
at every centre.

\subsubsection*{The Dirichlet energy}
To extend the definition to manifolds, we need a formula
independent of the angular decomposition. Differentiating the
integral in~\eqref{eq:sphere-I} and applying Green's first identity
gives
\begin{equation}\label{eq:green-first}
 \begin{aligned}
 I'(r)
 &=2\int_{\Sph^{n-1}}u(r\omega)
                    \partial_r u(r\omega)\dd\omega\\
 &=2r^{1-n}\int_{\partial B_r(0)}
                 u\frac{\partial u}{\partial\nu}\dd A\\
 &=2r^{1-n}\int_{B_r(0)}|\nabla u|^2\dd x,
 \end{aligned}
\end{equation}
where $\nu$ is the outward unit normal and the last equality
uses $\Delta u=0$. Introducing the normalized Dirichlet energy
\begin{equation}\label{eq:euclidean-D}
 D(r)=r^{2-n}\int_{B_r(0)}|\nabla u|^2\dd x,
\end{equation}
we arrive at the classical expression for Almgren's frequency
function~\cite{Lin},
\begin{equation}\label{eq:almgren}
 \boxed{
 \F(r)=\frac{D(r)}{I(r)}
      =\frac{r\displaystyle\int_{B_r(0)}
                          |\nabla u|^2\dd x}
             {\displaystyle\int_{\partial B_r(0)}
                          u^2\dd A}.
 }
\end{equation}
In the conducting disc, this formula recovers $k$ by dividing
the dissipated power $\mathcal P_k$ in~\eqref{eq:power} by $I(1)=\pi$.

\subsection{Harmonic functions on Riemannian manifolds}

On a Riemannian manifold $(M^n,g)$, a function $u$ is harmonic if
it satisfies the Laplace--Beltrami equation
\[
 \Delta_g u=0,
\]
where, in local coordinates,
\begin{equation}\label{eq:laplace}
 \Delta_g u=
 \frac{1}{\sqrt{|g|}}
 \sum_{i,j=1}^n
 \frac{\partial}{\partial x_i}
 \left(\sqrt{|g|}\,g^{ij}
 \frac{\partial u}{\partial x_j}\right).
\end{equation}
Here $|g|=\det(g_{ij})$ and $(g^{ij})=(g_{ij})^{-1}$. For the
Euclidean metric $g_{ij}=\delta_{ij}$ we recover the ordinary
Laplacian. In general the coefficients of this second-order
elliptic equation depend on the geometry of the manifold.

\subsubsection*{How the geometry affects the radial exponent}
Consider the cone obtained by identifying the radial edges of
a planar sector of angle $2\pi a$, where $0<a\le1$. With $\theta\in[0,2\pi)$,
the angle in the sector is $a\theta$, so the metric away from
the vertex is
\[
 g=\mathrm dr^2+a^2r^2\mathrm d\theta^2.
\]
Along a circle of radius $r$, the length element is
$ar\,\mathrm d\theta$ and the circumference is $2\pi ar$.
By~\eqref{eq:laplace}, the Laplace--Beltrami operator takes the form
\[
 \Delta_g=\partial_{rr}+\frac1r\partial_r
                     +\frac1{a^2r^2}\partial_{\theta\theta}.
\]
For $u(r,\theta)=r^\gamma\cos(k\theta)$, we find
\[
 \Delta_g u=
 r^{\gamma-2}
 \left(\gamma^2-\frac{k^2}{a^2}\right)\cos(k\theta).
\]
Thus for $k\ge1$ the harmonic mode of positive homogeneity is
\[
 u(r,\theta)=r^{k/a}\cos(k\theta).
\]
The function still completes $k$ oscillations on each circle,
but the radial exponent is now $k/a$. For example, halving
the angle of the cone doubles the growth exponent of every
nonconstant mode.

More generally, on an $n$-dimensional cone with metric
$\mathrm dr^2+r^2g_Y$ and smooth compact cross-section $(Y,g_Y)$,
the function $r^\gamma\varphi(y)$ is harmonic away from the
vertex precisely when
\begin{equation}\label{eq:cone-degree}
 -\Delta_{g_Y}\varphi=\gamma(\gamma+n-2)\varphi.
\end{equation}
Thus the eigenvalues of the Laplacian on the cross-section
determine the possible orders of homogeneity. On a fixed cone
each angular mode retains its radial exponent at every scale.
This suggests varying the cross-section with the radius
to change the growth rates of the modes.

\subsection{The frequency function on a manifold}

Assume henceforth that $(M^n,g)$ is a complete noncompact
Riemannian manifold of dimension $n\ge3$ with $\Ric_g\ge0$.
Fix $p\in M$ and suppose that the asymptotic volume ratio
\begin{equation}\label{eq:avr}
 V_M=\lim_{R\to\infty}\frac{\vol B_R(p)}{\omega_n R^n}
\end{equation}
is positive. Here $B_R(p)$ is the geodesic ball of radius $R$
centred at $p$ and $\omega_n$ is the volume of the Euclidean
unit ball in $\R^n$. We refer to this property as Euclidean
volume growth.

\subsubsection*{The choice of radius}
To use the energy quotient on $M$, we first have to decide which
sets will take the place of Euclidean balls and spheres. The
geodesic distance from $p$ is the natural first choice. It may,
however, fail to be smooth away from $p$, and its power
$d_g(p,\cdot)^{2-n}$ is generally not harmonic there.

A different choice is suggested by the Euclidean fundamental
solution
\[
 \Green_{\R^n}(p,x)=
 \frac{1}{n(n-2)\omega_n}|x-p|^{2-n}.
\]
Solving for $|x-p|$ expresses the distance in terms of the Green
function. We use this expression on $M$ with the minimal positive
Green function $\Green(p,\cdot)$, normalized by
\begin{equation}\label{eq:green}
 -\Delta_g\Green(p,\cdot)=\delta_p,
\end{equation}
and define the \emph{Green radius} by
\begin{equation}\label{eq:green-radius}
 b(x)=\big[n(n-2)\omega_n\Green(p,x)\big]^{1/(2-n)},
 \qquad b(p)=0.
\end{equation}
In Euclidean space $b(x)=|x-p|$. On $M$, the function $b$
is smooth away from $p$, and $b^{2-n}$ is a constant multiple
of $\Green(p,\cdot)$. Since the Dirac mass $\delta_p$ is
supported at $p$, we have
\begin{equation}\label{eq:green-harmonic}
 \Delta_g b^{2-n}=0,
 \qquad\text{or equivalently}\qquad
 \diver_g(b^{1-n}\nabla b)=0
 \quad\text{on }M\setminus\{p\}.
\end{equation}

\subsubsection*{The weight on the level sets}
The set $\{b=s\}=\{x\in M:b(x)=s\}$ now plays the role of
the sphere of radius $s$, and $\{b\le s\}$ that of the closed
ball. For a nonconstant real harmonic function $u$, we use the
frequency function of~\cite{CM} with the normalization
in~\cite[Section~4]{XuG},
\begin{equation}\label{def}
 \begin{gathered}
 I(s)=s^{1-n}\int_{b=s}u^2|\nabla b|\dd A,\qquad
 D(s)=s^{2-n}\int_{b\le s}|\nabla u|^2\dd V,\\
 \F(s)=\frac{D(s)}{I(s)}\quad\text{when }I(s)>0,
 \qquad s>0.
 \end{gathered}
\end{equation}
To see why the weight $|\nabla b|$ occurs in $I$, observe that
on a regular level the outward unit normal is
$\nu=\nabla b/|\nabla b|$. The normal component of the vector
field $u^2b^{1-n}\nabla b$ is therefore $s^{1-n}u^2|\nabla b|$.
Thus $I(s)$ is exactly the outward flux of this field through
$\{b=s\}$. In Euclidean space $|\nabla b|=1$ away from $p$,
and~\eqref{def} reduces to the Euclidean definitions
\eqref{eq:sphere-I}, \eqref{eq:euclidean-D} and~\eqref{eq:almgren}.

This choice of weight preserves the Euclidean relation between
frequency and growth. Indeed, the harmonicity of $u$
and~\eqref{eq:green-harmonic} give
\[
 I'(s)=\frac2sD(s),\qquad
 \F(s)=\frac{sI'(s)}{2I(s)}
\]
as we prove in Section~\ref{sec:green}.

\subsubsection*{What polynomial growth controls}
Suppose that
\begin{equation}\label{eq:poly}
 |u(x)|\le C(1+d_g(p,x))^d
\end{equation}
for some finite $d$. By~\eqref{eq:green-distance} below, $b$ is
comparable to $d_g(p,\cdot)$ at infinity. Thus $|u|\le Cs^d$
on $\{b=s\}$ for large $s$.
The flux identity~\eqref{flux} gives
$s^{1-n}\int_{b=s}|\nabla b|\dd A=n\omega_n$. It follows that
\begin{equation}\label{eq:poly-I}
 I(s)\le C's^{2d}
\end{equation}
for all sufficiently large $s$.

If $\F$ were nondecreasing, as in~\eqref{eq:variance}, then for
any $s>s_0>0$ the identity~\eqref{dub} would give
\[
 \begin{aligned}
 \log\frac{I(s)}{I(s_0)}
 &=2\int_{s_0}^s\frac{\F(r)}r\dd r\\
 &\ge 2\F(s_0)\log\frac{s}{s_0}.
 \end{aligned}
\]
Exponentiating gives
\[
 I(s)\ge I(s_0)
 \left(\frac{s}{s_0}\right)^{2\F(s_0)},
\]
and comparison with the upper bound~\eqref{eq:poly-I} as $s\to\infty$ would
force $\F(s_0)\le d$. Since $s_0$ was arbitrary, we would
have a bound at every scale.

On a manifold the frequency may decrease. For $s>1$ \eqref{dub} still gives
\[
 \frac{\log I(s)-\log I(1)}{2\log s}
 =\frac1{\log s}\int_1^s\F(r)\frac{\dd r}{r},
\]
but the growth bound now controls only the average of $\F$ in
the variable $\log s$. Large values on individual intervals
are consistent with this bound if the total contribution of
those intervals to the integral is small compared with $\log s$.

\subsection{The question of Colding and Minicozzi}

With frequency defined by~\eqref{def} and polynomial growth
by~\eqref{eq:poly}, the first question
in~\cite[Conjecture~1.3(a)]{XuG} reads as follows.

\medskip
\noindent
\emph{Does every nonconstant harmonic function of polynomial
growth on a complete Riemannian manifold with nonnegative
Ricci curvature and Euclidean volume growth have bounded
frequency?}
\par\medskip

The answer is affirmative for functions of linear
growth~\cite[Theorem~1.5]{XuG} and, for arbitrary polynomial
growth, under the additional assumption that the tangent cone
at infinity is unique~\cite[Theorem~1.11]{XuT}.

To understand this assumption, take a sequence $R_j\to\infty$
and rescale the metric by setting
\begin{equation}\label{eq:blowdown}
 g_j=R_j^{-2}g.
\end{equation}
Since $d_{g_j}=R_j^{-1}d_g$, a ball of radius $R_j$ in the
original metric becomes a unit ball in the rescaled metric.
Under our assumptions, a subsequence of the pointed manifolds
$(M,g_j,p)$ converges in the pointed Gromov--Hausdorff sense to
a metric cone, called a \emph{tangent cone at infinity}
(see~\cite[Section~2]{XuT}). Uniqueness means that
every choice of radii and convergent subsequence gives the same
cone up to a vertex-preserving isometry.

If the cone is nonunique, the manifold may resemble different
cones on different large annuli. Recall from~\eqref{eq:cone-degree} that on each cone the
angular spectrum determines the radial exponents. If the spectra
of the cross-sections differ, we may therefore expect the same
harmonic function to grow at different rates on these annuli.

In~\cite[Example~11.4]{CM}, a manifold with nonunique tangent
cones admits a harmonic function of polynomial growth whose
frequency oscillates between two distinct finite values. In our
construction, the frequency takes arbitrarily large values even
though the order of growth exists.

\begin{theorem}\label{thm}
The manifold $M=\R^3\times\Sph^2$ admits a smooth complete
metric $g$ with positive Ricci curvature, Euclidean volume
growth and quadratic curvature decay. For some $p\in M$
there is a nonconstant real harmonic function $u$ of
polynomial growth such that
\[
 0<\lim_{R\to\infty}
 \frac{\log\sup_{B_R(p)}|u|}{\log R}<\infty,
 \qquad
 \limsup_{s\to\infty}\F(s)=\infty.
\]
\end{theorem}

\subsection{The idea of the construction}\label{sec:idea}

The Euclidean bound~\eqref{eq:euclidean-bound} shows why the two conclusions of
Theorem~\ref{thm} are difficult to reconcile. To make the
frequency unbounded, one would like to introduce modes of
arbitrarily high degrees. In Euclidean space, a single nonzero
mode of degree $k$ in~\eqref{eq:expansion} carries the factor $r^k$ and rules out any
growth bound of order $d<k$, however small its coefficient.
Infinitely many distinct degrees would preclude polynomial
growth altogether.

We need a geometry in which a mode of high degree can dominate
on one annulus and a mode of lower degree can take over farther
out. The cone calculation in~\eqref{eq:cone-degree} suggests varying the angular eigenvalues
with the radius. The difficulty is to do so while retaining
positive Ricci curvature and Euclidean volume growth.

\subsubsection*{Varying the geometry while preserving volume growth}
Perelman's construction in~\cite{Perelman} gives a complete
four-dimensional manifold with positive Ricci curvature, Euclidean
volume growth and nonunique tangent cones at infinity.
It illustrates how the shape of a cross-section can vary while
its volume stays fixed at a given radius.

Let $\sigma_1,\sigma_2,\sigma_3$ be a standard left-invariant
orthonormal coframe on the unit three-sphere. At each point these
one-forms give the components of a tangent vector in an orthonormal
basis. Thus the round metric is
\[
 g_{\Sph^3}=\sigma_1^2+\sigma_2^2+\sigma_3^2,
\]
and the Euclidean metric on $\R^4$ takes the polar form
\[
 g_{\rm E}=\mathrm dr^2+r^2
 (\sigma_1^2+\sigma_2^2+\sigma_3^2).
\]
Perelman allows a different scale factor in each of the three
angular directions and considers the metric
\[
 g=\mathrm dr^2+A(r)^2\sigma_1^2+B(r)^2\sigma_2^2
                 +C(r)^2\sigma_3^2.
\]
For sufficiently large $r$ he takes
\begin{equation}\label{eq:perelman}
 \begin{aligned}
 A(r)&=\frac r{10}\big(1+\varphi(r)\sin(\log\log r)\big),\\
 B(r)&=\frac r{10}\big(1+\varphi(r)\sin(\log\log r)\big)^{-1},\\
 C(r)&=\frac r{10}(1-\gamma(r)),
 \end{aligned}
\end{equation}
where $\varphi$ and $\gamma$ are suitably chosen smooth functions
tending to small positive constants at infinity.

The reason for the reciprocal factors in $A$ and $B$ becomes
apparent when we compute the volume element. Taking the square
root of the determinant of the metric gives
\[
 \mathrm d V_g=A(r)B(r)C(r)\dd r\dd\omega,
\]
where $\dd\omega$ denotes the standard volume element on the
unit three-sphere. Stretching one direction and compressing the
other by the same factor leaves $A(r)B(r)=r^2/100$. Hence
\[
 \mathrm d V_g=\frac{r^3}{1000}(1-\gamma(r))\dd r\dd\omega.
\]
The oscillating terms cancel. Since $\gamma$ tends to a constant
strictly smaller than one, integration gives Euclidean volume growth.

The oscillation is still visible in the shape of the cross-section.
Indeed, the ratio
\[
 \frac{A(r)}{B(r)}
 =\big(1+\varphi(r)\sin(\log\log r)\big)^2
\]
has no limit as $r\to\infty$. To see what happens under rescaling,
write $r=R\rho$. The change in phase is
$\log\log(R\rho)-\log\log R=\log(1+\log\rho/\log R)$, which tends
to zero uniformly for $\rho$ in compact subsets of $(0,\infty)$.
It follows that
\[
 \sin(\log\log(R\rho))-\sin(\log\log R)
 \longrightarrow0,
\]
with the same uniformity. Thus $\sin(\log\log r)$ oscillates
indefinitely, yet its variation on each annulus $[R,2R]$ tends
to zero as $R\to\infty$.

In particular, choose two sequences of radii satisfying
\[
 \log\log R_j=2\pi j,\qquad
 \log\log\widetilde R_j=2\pi j+\frac{\pi}{2},
\]
so that for each fixed $\rho>0$,
\[
 \sin(\log\log(R_j\rho))\longrightarrow0,\qquad
 \sin(\log\log(\widetilde R_j\rho))\longrightarrow1.
\]
Writing $\varepsilon=\lim_{r\to\infty}\varphi(r)>0$, we obtain
\[
 \frac{A(R_j\rho)}{B(R_j\rho)}\longrightarrow1,\qquad
 \frac{A(\widetilde R_j\rho)}{B(\widetilde R_j\rho)}
 \longrightarrow(1+\varepsilon)^2.
\]
Along each sequence the three rescaled angular factors converge
to constant multiples of $\rho$, giving a cone in the limit.
The curvature formulas in~\cite[p.~165]{Perelman} show that the
two limiting cross-sections have different scalar curvatures and
hence are not isometric. To complete the construction, Perelman
chooses $\varphi$ and $\gamma$ so as to ensure positive Ricci
curvature and smooths the metric near the origin.

\subsubsection*{Why we use two spheres}
In our construction the reciprocal changes of scale act on two
spherical factors. Write a point of $M=\R^3\times\Sph^2$ as
$(x,\omega_2)$ and put $r=|x|$. For $r>0$ we have $x=r\omega_1$,
so each level of $r$ is a copy of $\Sph^2\times\Sph^2$. Only the
first sphere collapses at $r=0$. With $g_1,g_2$ the unit round
metrics on the two spheres, we start with the metric
\begin{equation}\label{eq:warped}
 \bar g=\mathrm dr^2+f_1(r)^2g_1+f_2(r)^2g_2.
\end{equation}
At each fixed $r>0$ the cross-section is the product of two
spheres of radii $f_1(r)$ and $f_2(r)$. This is a \emph{doubly
warped product}, and $f_1,f_2$ are its warping functions.

On a two-sphere of radius $f$, rescaling~\eqref{eq:sphere-spectrum}
gives the eigenvalue $k(k+1)/f^2$ of the negative Laplace--Beltrami
operator for degree $k$. Changing the radius of a single sphere multiplies
all its eigenvalues by the same factor, so their order cannot
change. On two different spheres we can change this order.
For example, the eigenvalues of a degree-two harmonic on the first
sphere and a degree-one harmonic on the second are, respectively,
\[
 \frac6{f_1(r)^2}
 \qquad\text{and}\qquad
 \frac2{f_2(r)^2}.
\]
If $f_1(r)/f_2(r)>\sqrt3$, the degree-one mode has the larger
eigenvalue.

With $t=\log r$, the eigenvalues in the radial
equation~\eqref{rad} become $k(k+1)(r/f_i)^2$, so the common factor $r^2$ leaves the comparison
unchanged. Keeping $f_1/f_2$ sufficiently far above $\sqrt3$
on a long enough interval of $t$ makes the radial amplitude of
the degree-one mode grow faster than that of the degree-two mode.
As in Perelman's construction~\eqref{eq:perelman}, the change
\[
 f_1\longmapsto f_1e^h,\qquad
 f_2\longmapsto f_2e^{-h}
\]
multiplies $f_1/f_2$ by $e^{2h}$ while preserving the volume
density $f_1^2f_2^2$. Thus we can reverse the order of the
eigenvalues without changing the volume element.

We use this observation to construct successive chains of
transitions between degrees
\[
 1\longrightarrow2\longrightarrow\cdots\longrightarrow m
 \longrightarrow m-1\longrightarrow\cdots\longrightarrow1,
\]
switching from one sphere to the other at every step.
For example, the first two steps take us from degree one on
the second sphere to degree two on the first and then to degree
three on the second.

\subsubsection*{Passing from one harmonic mode to another}
Consider a single transition from $u_1$ to $u_2$, both harmonic
with respect to $\bar g$. We arrange for the radial amplitude of
$u_2$ to grow faster than that of $u_1$ and normalize the two
amplitudes to agree at the midpoint of the transition interval
in $t$, as in~\eqref{eq:crossing}. Well before the midpoint we begin to introduce $u_2$.
With a smooth radial cutoff $\chi$ increasing from $0$ to $1$,
we set
\[
 u=u_1+\chi u_2.
\]
This takes us from $u_1$ to $u_1+u_2$. Where the cutoff varies,
the product rule gives
\[
 \Delta_{\bar g}u
 =u_2\Delta_{\bar g}\chi
 +2\langle\nabla\chi,\nabla u_2\rangle_{\bar g}.
\]
The cutoff can therefore destroy harmonicity even though each
of the two modes is harmonic.

We keep $u$ fixed and change the metric only where the cutoff
varies. Denote the corrected metric by $g$ and put
$L=\Delta_g-\Delta_{\bar g}$. The equation we wish to satisfy is
\[
 \begin{aligned}
 0=\Delta_g u
 &=u_2\Delta_{\bar g}\chi
   +2\langle\nabla\chi,\nabla u_2\rangle_{\bar g}\\
 &\quad+Lu_1+L(\chi u_2).
 \end{aligned}
\]
Only $u_2$ and its derivatives enter the cutoff error, since
we have multiplied only $u_2$ by $\chi$. Changing the metric,
however, changes the operator acting on \emph{both} modes.
In particular, $u_1$ need no longer be harmonic for $g$.
We can therefore use the term $Lu_1$ to help cancel the error.
This is why we vary $\chi$ where the radial amplitude of $u_2$
is exponentially small compared with that of $u_1$.

Once $\chi=1$, the sum $u_1+u_2$ is harmonic for $\bar g$.
We keep both modes through the midpoint, so no change of metric
is needed where their amplitudes are comparable. Farther out,
when the amplitude of $u_1$ has become exponentially small
compared with that of $u_2$, we gradually remove $u_1$ with
a second cutoff. The same argument applies with the roles of the
two modes interchanged. The five stages of this transition are
given in~\eqref{eq:pieces} and illustrated in Figure~\ref{fig:transfer}.

\subsubsection*{How the metric corrects the error}
In the coordinate $t=\log r$, we equip the cylinder
$\R\times\Sph^2\times\Sph^2$ with the fixed product metric
$g_\ast=\mathrm dt^2+g_1+g_2$.
Write $\nabla_\ast$ and $\diver_\ast$ for its gradient and
divergence. For the background metric $\bar g=e^{2t}H_0$,
put $B_0=(\det H_0)^{1/2}H_0^{-1}$, with the determinant and
inverse computed in a $g_\ast$-orthonormal basis.
In the divergence form of the equation derived in~\eqref{density},
the cutoff error separates into a radial and an angular factor,
\[
 \diver_\ast(e^{3t}B_0\nabla_\ast u)=e^{3t}E(t)Y_k(\omega).
\]
Here $Y_k$ is the spherical harmonic of the mode being introduced
or removed. Since $\Delta_{\Sph^2}Y_k=-k(k+1)Y_k$
by~\eqref{eq:sphere-spectrum}, the tangential vector field
\[
 W=\frac{E(t)}{k(k+1)}\nabla_\ast Y_k
\]
satisfies $\diver_\ast(e^{3t}W)=-e^{3t}E(t)Y_k$. Indeed,
the angular derivatives do not act on $e^{3t}E(t)$.
It therefore suffices to find a small symmetric matrix $S$
such that $S\nabla_\ast u=W$. Then
\[
 \diver_\ast\big(e^{3t}(B_0+S)\nabla_\ast u\big)=0.
\]
For $S$ sufficiently small, $B_0+S$ remains positive definite
and determines a metric for which $u$ is harmonic
by~\eqref{density}.

To estimate the size of $S$, recall that the smaller mode
determines $W$, while $\nabla_\ast u$ contains both modes. We need
a lower bound for $|\nabla_\ast u|$ even at points where the spherical
harmonic of the larger mode vanishes. For the harmonics in~\eqref{eq:spherical-mode},
\eqref{zonalmin} and~\eqref{riccati} show that the radial and angular derivatives of this mode
cannot both be small relative to its amplitude. After dividing both sides of $S\nabla_\ast u=W$ by the larger
radial amplitude, we use~\eqref{eq:S} to construct $S$ with
$|S|\le C|W|/|\nabla_\ast u|$.

The exponential separation of the amplitudes in~\eqref{ratios}
makes the perturbation of the rescaled metric exponentially small
together with its first two derivatives~\eqref{metricbound}.
These are precisely the derivatives that enter the Ricci tensor.
The resulting change in curvature is smaller than the positive
lower bound~\eqref{margin} for the background metric, as we
verify in Section~\ref{sec:curvature}.

\subsubsection*{Growth over a chain and growth at infinity}
Returning to degree one at the end of each chain slows the growth
of the amplitude, but the increase accumulated during the chain
remains. We must therefore control the sum of these increases.
We work in the variable $t=\log r$ and separate the chains by
long intervals on which only the degree-one mode is present.
Fix a sufficiently large constant $T>0$, independent of $m$.
With the choice of times in~\eqref{times}, the $m$th chain, $m\ge2$, begins at
\[
 T_m=8^mT.
\]
Each of its $2(m-1)$ transitions has length $T_m^{7/8}$ in $t$.
For a mode of degree $k$ with radial amplitude $A(t)$,
the estimate~\eqref{riccati} gives
$ck\le \frac{\mathrm d}{\mathrm dt}\log A(t)\le Ck$, where
$c,C>0$ are independent of $k$.
Since the degree never exceeds $m$ during this chain, its
contribution to the logarithm of the amplitude is at most
$Cm^2T_m^{7/8}$. Summing over the chains begun by time $t$ gives the estimate in~\eqref{budget},
\[
 \sum_{T_m\le t} Cm^2T_m^{7/8}
 \le C'(\log t)^2t^{7/8}=o(t).
\]
Thus the degree-one mode on the intervening intervals determines
the global order of growth.

Now consider what happens \emph{within} the $m$th chain.
We choose $R_m$ in~\eqref{eq:Rm} so that only the degree-$m$
mode is present on the annulus $R_m\le r\le2R_m$. Write
$U(R)=\max_{r=R}|u|$ as in~\eqref{eq:U}.
Doubling the radius increases $t$ by $\log 2$. On this annulus
$U(r)=A(\log r)$, since the angular factor has maximum absolute
value one. Integrating the lower bound $cm$ gives
\[
 \log\frac{U(2R_m)}{U(R_m)}\ge cm\log 2,
 \qquad U(2R_m)\ge 2^{cm}U(R_m).
\]
Combining the two growth estimates~\eqref{growth} and~\eqref{eq:doubling}, we obtain
\[
 \lim_{R\to\infty}\frac{\log U(R)}{\log R}=\alpha,
 \qquad
 \limsup_{R\to\infty}\frac{U(2R)}{U(R)}=\infty,
\]
where
\[
 \alpha=\frac{\sqrt{3209}-3}{2}
\]
is the positive root of $\alpha(\alpha+3)=2/a^2$ with $a=1/20$ as in~\eqref{eq:alpha}.
Here $a$ is the common limiting value of $f_i(r)/r$ along
the intervals between chains, and $\alpha$ is the growth exponent
of the degree-one mode there. The maximum principle and the
comparison of $r$ with $d_g(p,\cdot)$ in~\eqref{eq:distance} give the same order of
growth on geodesic balls. Thus a well-defined order of growth
does not imply a uniform doubling estimate.

\subsubsection*{From growth on annuli to frequency}
The last step is to pass from the maximum of $|u|$ on a
coordinate sphere to the weighted integral $I$ over a Green
level as in~\eqref{def}. Green's first identity on $\{r<2R_m\}$ expresses the
energy of $u$ inside this region as an integral over its
boundary. Only the degree-$m$ mode is present there, so we
can estimate this integral using its radial amplitude and
derivative. In dimension five we obtain the estimate proved in~\eqref{boundary},
\[
 \int_{r<2R_m}|\nabla u|^2\dd V_g
 =\int_{r=2R_m}u\,\partial_r u\dd A_g
 \ge cR_m^3 U(2R_m)^2.
\]
The surface measure contributes a factor of order $R_m^4$,
and the radial derivative contributes $R_m^{-1}$ through
$\partial_r=r^{-1}\partial_t$. The resulting factor $R_m^3$
cancels the normalization $s^{-3}$ in $D(s)$ up to a constant
when $s$ is a fixed multiple of $R_m$.

Since $b/r\to\beta=V_M^{1/3}>0$ by~\eqref{basy}, the Green level
$\{b=\beta R_m/2\}$ lies inside $\{r<R_m\}$ for large $m$,
and $\{b<4\beta R_m\}$ contains $\{r\le2R_m\}$. The first
inclusion gives an upper bound by the maximum principle
and the flux identity~\eqref{flux}. The second gives a lower bound for
$D(4\beta R_m)$ via~\eqref{boundary}. Using the inequality
$I(2s)-I(s)\ge c_5D(s)$ with $c_5>0$ from~\eqref{inc}, we obtain
\[
 I(\beta R_m/2)\le C U(R_m)^2,\qquad
 I(8\beta R_m)\ge c U(2R_m)^2.
\]
The ratio of the two Green radii is $16$, while the
ratio of the corresponding values of $I$ grows at least
exponentially in $m$. By the logarithmic growth identity~\eqref{dub},
\[
 2\log(16)\max_{\beta R_m/2\le s\le8\beta R_m}\F(s)
 \ge \log\frac{I(8\beta R_m)}{I(\beta R_m/2)}
 \ge 2cm\log 2-O(1).
\]
Thus a single doubling of the radius in each chain forces the
frequency to reach at least a fixed positive multiple of $m$,
while the long gaps between chains determine the global order
of growth.

\section{Two estimates for the Green levels}\label{sec:green}

Let $b$ be the Green radius in~\eqref{eq:green-radius} and let
$I,D,\F$ be as in~\eqref{def}. Write
\begin{equation}\label{eq:energy}
 \mathcal E(s)=\int_{b<s}|\nabla u|^2\dd V,
 \qquad D(s)=s^{2-n}\mathcal E(s).
\end{equation}
We first compare the Green sublevels
\begin{equation}\label{eq:sublevel}
 \Omega_s=\{x\in M:b(x)<s\}
\end{equation}
with geodesic balls centred at $p$. We use the Green function
asymptotic from~\cite{CM97c} in the form
of~\cite[Theorem~1.1]{LTW}. The volume constant in the latter
reference is
$\lim_{R\to\infty}R^{-n}\vol B_R(p)=\omega_n V_M$
by~\eqref{eq:avr}. With the normalization in~\eqref{eq:green},
the formula reads
\[
 \lim_{d_g(p,x)\to\infty}
 n(n-2)\omega_n V_M\,d_g(p,x)^{n-2}\Green(p,x)=1.
\]
By~\eqref{eq:green-radius}, the expression inside the limit is
$V_M\bigl(d_g(p,x)/b(x)\bigr)^{n-2}$. Hence
\begin{equation}\label{eq:green-distance}
 \lim_{d_g(p,x)\to\infty}\frac{b(x)}{d_g(p,x)}
 =V_M^{1/(n-2)}.
\end{equation}

More explicitly, given $0<\varepsilon<1$, outside a compact set
we have
\[
 \frac{1-\varepsilon}{V_M}
 \le \left(\frac{d_g(p,x)}{b(x)}\right)^{n-2}
 \le \frac{1+\varepsilon}{V_M}.
\]
The left inequality gives a sufficient condition for $b(x)<s$,
while the right one bounds the distance of every point in
$\Omega_s$ from $p$. Thus, for all sufficiently large $s$,
\[
 B_{s((1-\varepsilon)/V_M)^{1/(n-2)}}(p)
 \subseteq \Omega_s
 \subseteq B_{s((1+\varepsilon)/V_M)^{1/(n-2)}}(p).
\]
Indeed, for such $s$ both the inner ball and $\Omega_s$ contain
the exceptional compact set. In particular, every $\Omega_s$ is
bounded and hence relatively compact by completeness of $M$.

\medskip
\noindent\textit{A volume integral for $I(s)$.}
To differentiate $I(s)$, we first express it as an integral
over $\Omega_s$. For a regular value $s>0$ of $b$, Green's
second identity reads
\begin{equation}\label{eq:green-second}
 \int_{\Omega_s}(v\Delta f-f\Delta v)\dd V
 =
 \int_{\partial\Omega_s}
 \left(v\frac{\partial f}{\partial\nu}
       -f\frac{\partial v}{\partial\nu}\right)\dd A,
\end{equation}
where $\nu$ denotes the outward unit normal to
$\partial\Omega_s$. We apply this identity to
\[
 f=u^2,\qquad v=b^{2-n}-s^{2-n}.
\]
Then $v$ vanishes on $\partial\Omega_s=\{b=s\}$ and,
by~\eqref{eq:green} and~\eqref{eq:green-radius},
\[
 -\Delta v=-\Delta b^{2-n}
 =n(n-2)\omega_n\delta_p.
\]
Moreover, the harmonicity of $u$ implies that
\[
 \Delta(u^2)=2u\Delta u+2|\nabla u|^2
            =2|\nabla u|^2.
\]
Substitution into~\eqref{eq:green-second} gives
\[
 \begin{aligned}
 &2\int_{b<s}(b^{2-n}-s^{2-n})|\nabla u|^2\dd V
   +n(n-2)\omega_n u(p)^2=-\int_{b=s}u^2
       \frac{\partial b^{2-n}}{\partial\nu}\dd A.
 \end{aligned}
\]
The term at $p$ follows from the distributional identity
for $-\Delta v$. Equivalently, one can remove a small geodesic
ball about $p$ and let its radius tend to zero.

Since $\nu=\nabla b/|\nabla b|$ on $\{b=s\}$,
\[
 \frac{\partial b^{2-n}}{\partial\nu}
 =(2-n)b^{1-n}\langle\nabla b,\nu\rangle
 =-(n-2)s^{1-n}|\nabla b|.
\]
The boundary integral, including its minus sign, is therefore
$(n-2)I(s)$ by~\eqref{def}. Dividing by $n-2$ gives
\begin{equation}\label{volume}
 I(s)=n\omega_n u(p)^2+
 \frac{2}{n-2}\int_{b<s}
 (b^{2-n}-s^{2-n})|\nabla u|^2\dd V .
\end{equation}

\medskip
\noindent\textit{Critical levels.}
We extend~\eqref{volume} to every $s>0$ by interpreting
the surface integral in~\eqref{def} over the regular part
\begin{equation}\label{eq:regular-part}
 \Sigma_s^*=\{x\in M:b(x)=s,\ |\nabla b(x)|>0\}.
\end{equation}
We first note that every level set of $b$ has zero volume.
Indeed, at a density point of a level set of positive volume,
the harmonic function $b^{2-n}-s^{2-n}$ would vanish to infinite
order. Otherwise, the leading Taylor term would give an open cone
on which the function has a fixed nonzero sign, contradicting density
one. Strong unique continuation would then force $b^{2-n}$ to be
constant away from $p$.

Fix a compact interval $J\subset(0,\infty)$ and choose
$\psi\in C_c^\infty(0,\infty)$ equal to one in a neighbourhood
of $J$. Set
\begin{equation}\label{eq:green-test}
 X=\psi(b)u^2 b^{1-n}\nabla b,\qquad
 \chi_\delta=\chi(|\nabla b|/\delta),
\end{equation}
where $\chi$ is a smooth nondecreasing function which vanishes
on $[0,1]$ and equals one on $[2,\infty)$.
Since $\chi_\delta X$ vanishes in a neighbourhood of the critical
set of $b$, the divergence theorem gives, for every $s\in J$,
\begin{equation}\label{eq:cutoff-flux}
 s^{1-n}\int_{\Sigma_s^*}u^2|\nabla b|\chi_\delta\dd A
 =\int_{b<s}\diver(\chi_\delta X)\dd V.
\end{equation}
Indeed, the boundary of $\Omega_s$ in~\eqref{eq:sublevel} is smooth wherever
$\chi_\delta X$ is supported, so only the regular part~\eqref{eq:regular-part} contributes.

Applying the product rule to $X$ in~\eqref{eq:green-test}
and using the divergence identity~\eqref{eq:green-harmonic}, we have
\[
 \diver X
 =b^{1-n}\langle\nabla(\psi(b)u^2),\nabla b\rangle,
\]
which vanishes on the critical set of $b$. Differentiating
$\chi_\delta$ introduces a factor $\delta^{-1}$, but on the
support of its derivative we have $|\nabla b|\le2\delta$.
The factor $\nabla b$ in $X$ thus gives
\[
 |\langle\nabla\chi_\delta,X\rangle|
 \le C|\nabla^2 b|\,
 \mathbf1_{\{\delta\le|\nabla b|\le2\delta\}}.
\]
All these fields are supported in a fixed compact set away from
$p$. Dominated convergence therefore gives
$\diver(\chi_\delta X)\to\diver X$ in $L^1$ as $\delta\downarrow0$.
On $\Sigma_s^*$ the functions $\chi_\delta$ increase to one,
so monotone convergence on the left of~\eqref{eq:cutoff-flux} gives
\[
 I(s)=\int_{b<s}\diver X\dd V,\qquad s\in J.
\]
Since every level of $b$ has zero volume, this integral is
continuous in $s$. The right-hand side of~\eqref{volume} is also
continuous by dominated convergence, since $b^{2-n}$ is locally
integrable. The density of regular values now gives~\eqref{volume}
for every $s>0$.

\medskip
\noindent\textit{The flux and growth identities.}
Taking $u\equiv1$ in~\eqref{volume} gives
\begin{equation}\label{flux}
 s^{1-n}\int_{b=s}|\nabla b|\dd A=n\omega_n.
\end{equation}
For nonconstant $u$, \eqref{volume} and unique continuation
give $I(s)>0$ for every $s>0$.

At a regular value $s$, the moving boundary contributes no term
when we differentiate~\eqref{volume}. Indeed, the coarea formula
gives the boundary term, apart from the constant factor, as
\[
 \int_{b=s}(b^{2-n}-s^{2-n})
          \frac{|\nabla u|^2}{|\nabla b|}\dd A=0.
\]
To justify differentiation at all levels at once, write
\[
 b^{2-n}-s^{2-n}=(n-2)\int_b^s w^{1-n}\dd w
 \qquad (0<b<s).
\]
Substitution in~\eqref{volume} and a change in the order of
integration by Tonelli's theorem give
\[
 I(s)=n\omega_n u(p)^2+
 2\int_0^s w^{1-n}\mathcal E(w)\dd w.
\]
The energy $\mathcal E$ in~\eqref{eq:energy} is continuous
because every level has zero volume. Hence, for every $s>0$,
\begin{equation}\label{Iprime}
 I'(s)=2s^{1-n}\mathcal E(s)=\frac{2D(s)}s.
\end{equation}
In particular, $I$ is nondecreasing and $\F=D/I$ is continuous.
Integrating $I'/I$ over $[s,v]$ and $I'$ over $[s,2s]$ gives,
respectively,
\begin{align}
 \log\frac{I(v)}{I(s)}
 &=2\int_s^v\F(w)\,\frac{\mathrm d w}{w}
 \qquad(0<s<v),\label{dub}\\
 I(2s)-I(s)&\ge c_nD(s),\qquad
 c_n=\frac{2(1-2^{2-n})}{n-2}.\label{inc}
\end{align}
Indeed, $\mathcal E(w)\ge\mathcal E(s)$ for $s\le w\le2s$, so
\[
 I(2s)-I(s)
 \ge 2\mathcal E(s)\int_s^{2s}w^{1-n}\dd w
 =\frac{2(1-2^{2-n})}{n-2}s^{2-n}\mathcal E(s)=c_nD(s).
\]

\section{A metric with variable sphere radii}
\subsection{The two radii}

We construct the warping functions of~\eqref{eq:warped} in two steps.
First we choose radii $F,G$ for which
\[
 g_0=\mathrm dr^2+F(r)^2g_1+G(r)^2g_2
\]
has positive Ricci curvature and Euclidean volume growth.
We then vary the ratio of the radii while keeping their product
fixed. The main point is to obtain a quantitative lower bound
for the Ricci tensor strong enough to preserve positivity when
we correct the metric to restore harmonicity.

For the initial radii, set
\begin{equation}\label{eq:a-w}
 a=\frac1{20},\qquad w(r)=(1+\log(1+r^2))^{-1/2}.
\end{equation}
Define
\begin{equation}\label{base}
 F(r)=ar+\tfrac34\arctan r+\tfrac15\int_0^r w(s)\dd s,
 \qquad G(r)=a\sqrt{1+r^2}.
\end{equation}

Since $w(r)\to0$, its average over $[0,r]$ tends to zero.
Thus $F(r)/r$ and $G(r)/r$ both tend to $a$ at infinity.
At the origin, $F$ is odd with $F'(0)=1$, and $G$ is even
with $G(0)=a>0$. These conditions give a smooth metric across the core
$\{0\}\times\Sph^2$. Indeed, in the coordinates $x=r\omega_1$
on $\R^3$, the first two terms of $g_0$ take the form
\[
 \mathrm dr^2+F^2g_1
 =\left(\frac Fr\right)^2|\mathrm dx|^2+
   \frac{1-(F/r)^2}{r^2}(x\cdot\mathrm dx)^2,
\]
and both coefficients extend smoothly as functions of $r^2=|x|^2$
near zero. The same holds for $G^2$.

\medskip
\noindent\textit{The three Ricci eigenvalues.}
For general radii $f_1,f_2$ in~\eqref{eq:warped}, choose a
$\gbar$-orthonormal basis $e_1,\ldots,e_5$ at a point with $r>0$.
Take $e_1=\partial_r$, with $e_2,e_3$ tangent to the first
sphere and $e_4,e_5$ tangent to the second.

Since the metric is invariant under independent
rotations of the two spheres, the Ricci curvature
is the same in all unit directions tangent to a
given sphere, and all off-diagonal components of
the Ricci tensor in this basis vanish. Consequently,
its matrix representation takes the form
\begin{equation}\label{eq:ric-matrix}
 \big(\Ric_{\gbar}(e_i,e_j)\big)_{i,j=1}^5
 =
 \begin{pmatrix}
 A&0&0&0&0\\
 0&B_1&0&0&0\\
 0&0&B_1&0&0\\
 0&0&0&B_2&0\\
 0&0&0&0&B_2
 \end{pmatrix}.
\end{equation}
Here $A=\Ric_{\gbar}(e_1,e_1)$ is the radial Ricci eigenvalue.
The angular Ricci eigenvalues $B_1$ and $B_2$ correspond to unit
vectors tangent to the first and second spheres, respectively.

Recall that the Ricci curvature in a unit direction
$e_i$ is obtained by summing the sectional curvatures
of the planes spanned by $e_i$ and the remaining
basis vectors,
\[
 \Ric_{\gbar}(e_i,e_i)
 =\sum_{j\ne i}K(e_i,e_j).
\]
For the metric~\eqref{eq:warped}, consider a plane spanned by
$\partial_r$ and a direction on the $i$th sphere, a plane tangent
to that sphere, and a plane spanned by one direction on each sphere.
Their sectional curvatures are, respectively,
\begin{equation}\label{eq:sectional}
 -\frac{f_i''}{f_i},\qquad
 \frac{1-(f_i')^2}{f_i^2},\qquad
 -\frac{f_1'f_2'}{f_1f_2}.
\end{equation}
For $e_1$ the sum contains two radial planes for each sphere.
For a basis vector tangent to the $i$th sphere it contains one
radial plane, one plane tangent to that sphere and two mixed planes.
Summing the corresponding terms in~\eqref{eq:sectional}, we obtain
the Ricci eigenvalues (see also~\cite[equations~(9)--(12)]{SY}),
\begin{equation}\label{ric}
 \begin{aligned}
 A&=-2\sum_{i=1}^2\frac{f_i''}{f_i},\\
 f_i^2B_i&=1-(f_i')^2-f_i f_i''
 -2f_i f_i'\frac{f_j'}{f_j},
 \qquad j\ne i.
 \end{aligned}
\end{equation}
Equivalently, in terms of the original metrics
$g_1$ and $g_2$, we have
\begin{equation}\label{eq:ric-split}
 \Ric_{\gbar}
 =A\,\mathrm dr^2+f_1^2B_1g_1+f_2^2B_2g_2.
\end{equation}

Thus $\gbar$ has positive Ricci curvature precisely when
\begin{equation}\label{eq:positive}
 A>0,\qquad B_1>0,\qquad B_2>0.
\end{equation}

\medskip
\noindent\textit{Derivatives of the initial radii.}
We verify~\eqref{eq:positive} for $(f_1,f_2)=(F,G)$.
Differentiating~\eqref{base} gives
\begin{equation}\label{eq:F-first}
 F'(r)=a+\frac{3}{4(1+r^2)}+\frac15w(r).
\end{equation}
Since $0<w(r)\leq1$, it follows that
\[
 a\leq F'(r)\leq a+\frac34+\frac15=1.
\]
Integrating over $[0,r]$ and using $F(0)=0$, we obtain
\begin{equation}\label{eq:F-bounds}
 ar\leq F(r)\leq r.
\end{equation}
Since $w'(r)=-rw(r)^3/(1+r^2)$ by~\eqref{eq:a-w},
a second differentiation gives
\begin{equation}\label{eq:F-second}
 -F''(r)=\frac{3r}{2(1+r^2)^2}
         +\frac{rw(r)^3}{5(1+r^2)}.
\end{equation}
In particular, $F$ is strictly concave for $r>0$.

For $G$ we have
\[
 G'(r)=\frac{ar}{\sqrt{1+r^2}},
 \qquad
 G''(r)=\frac{a}{(1+r^2)^{3/2}},
\]
and consequently
\begin{equation}\label{eq:G-derivatives}
 \frac{G'}{G}=\frac{r}{1+r^2},
 \qquad
 \frac{G''}{G}=\frac{1}{(1+r^2)^2}.
\end{equation}

\medskip
\noindent\textit{Positivity of the radial Ricci eigenvalue $A$.}
Since $F''<0$ and $G''>0$, the contribution from $F$ must
dominate that from $G$. Substituting~\eqref{eq:F-second}
and~\eqref{eq:G-derivatives} into~\eqref{ric} gives
\[
 A=-2\frac{F''}{F}-2\frac{G''}{G}
 =\frac{r}{F}\left(
   \frac{3}{(1+r^2)^2}
   +\frac{2w^3}{5(1+r^2)}
   \right)-\frac{2}{(1+r^2)^2}.
\]
Since $r/F\geq1$ by~\eqref{eq:F-bounds}, we obtain
\begin{equation}\label{baseRic}
 A\geq\frac{1}{(1+r^2)^2}+\frac{2w^3}{5(1+r^2)}>0.
\end{equation}
The arctangent in~\eqref{base} yields the first term, which
controls the curvature near $r=0$. The integral yields the
second term, which decays more slowly at infinity.

\medskip
\noindent\textit{Positivity of the angular Ricci eigenvalue $B_1$.}
By \eqref{ric},
\[
 F^2B_1=1-(F')^2-FF''-2FF'\frac{G'}{G}.
\]
Put $z=r^2/(1+r^2)$. Since $0<F'\leq1$ and $a+3/4+1/5=1$,
\eqref{eq:F-first} gives
\[
 1-(F')^2\geq 1-F'
 =\frac34z+\frac15(1-w)\geq\frac34z.
\]
For the other two terms, we use~\eqref{eq:F-first},
\eqref{eq:F-second} and~\eqref{eq:G-derivatives} to write
\[
 \begin{aligned}
 -FF''&=\frac{Fr}{1+r^2}
   \left(\frac{3}{2(1+r^2)}+\frac{w^3}{5}\right),\\
 -2FF'\frac{G'}{G}
 &=\frac{Fr}{1+r^2}
   \left(-2a-\frac{3}{2(1+r^2)}-\frac{2w}{5}\right).
 \end{aligned}
\]
The terms from the arctangent cancel. Since $w\leq1$ and
$2a+2/5=1/2$, we obtain
\[
 \begin{aligned}
 -FF''-2FF'\frac{G'}{G}
 &=\frac{Fr}{1+r^2}
  \left(\frac{w^3}{5}-2a-\frac{2w}{5}\right)\\
 &\geq-\frac{Fr}{2(1+r^2)}\geq-\frac z2,
 \end{aligned}
\]
where we used $F\leq r$ in~\eqref{eq:F-bounds}. Hence
$F^2B_1\geq 3z/4-z/2=z/4$.

\medskip
\noindent\textit{Positivity of the angular Ricci eigenvalue $B_2$.}
The choice $G=a\sqrt{1+r^2}$ gives
\[
 GG'=a^2r,\qquad (G')^2+GG''=(GG')'=a^2.
\]
Thus~\eqref{ric} reduces to
\[
 G^2B_2=1-a^2-2a^2\frac{rF'}{F}.
\]
By~\eqref{eq:F-second}, $F'$ is decreasing, so
\[
 F(r)=\int_0^r F'(s)\dd s\geq rF'(r).
\]
It follows that $G^2B_2\geq 1-3a^2>0$.

Dividing the angular estimates by $F^2\leq r^2$ and
$G^2=a^2(1+r^2)$, respectively, and recalling~\eqref{baseRic},
we obtain
\begin{equation}\label{eq:base-positive}
 \begin{aligned}
 A&\geq\frac{1}{(1+r^2)^2}
       +\frac{2w^3}{5(1+r^2)},\\
 B_1&\geq\frac{1}{4(1+r^2)},\\
 B_2&\geq\frac{1-3a^2}{a^2(1+r^2)}.
 \end{aligned}
\end{equation}
The three lower bounds have strictly positive limits at $r=0$.
By smoothness of $g_0$, the Ricci curvature is therefore positive
also on the core.

\subsection{Varying the ratio}

To vary the ratio of the radii while preserving positivity
in~\eqref{eq:base-positive}, we modify $F,G$ from~\eqref{base}
using a smooth function $h$ of the logarithmic radius. Set
\begin{equation}\label{radii}
 t=\log r,\qquad f_1(r)=F(r)e^{h(t)},\qquad f_2(r)=G(r)e^{-h(t)}.
\end{equation}
The opposite signs in the exponents give
\begin{equation}\label{eq:radii-product}
 \frac{f_1}{f_2}=\frac{F}{G}e^{2h(t)},\qquad f_1f_2=FG.
\end{equation}
Thus we can change the ratio of the radii while keeping the volume
density $f_1^2f_2^2=F^2G^2$ fixed. The same choice of signs will
lead to a cancellation in the radial Ricci curvature.

Primes denote differentiation with respect to $r$ and dots
differentiation with respect to $t$. We take $h(t)=0$ for $t\leq T_0$
and assume that, for $t\geq T_0$,
\begin{equation}\label{slow}
 |h|\leq 1,\qquad |\dot h|\leq C_*t^{-7/8},\qquad
 |\ddot h|\leq C_*t^{-7/4}.
\end{equation}
Here $C_*>0$ is fixed and $T_0$ will be chosen sufficiently large.
The function $h$ may still change by an amount of order one, provided
we allow a sufficiently long interval of logarithmic radii.

\medskip
\noindent\textit{The Ricci tensor in the new coordinate.}
Let $A,B_1,B_2$ denote the Ricci eigenvalues in~\eqref{eq:ric-matrix} for the radii $f_1,f_2$.
Since $r=e^t$, we have $\mathrm dr=r\,\mathrm dt$ and
$\partial_t=r\partial_r$. The vector $\partial_r$ has unit length
in $\gbar$, whereas $\partial_t$ has length $r$. By bilinearity,
\[
 \Ric_{\gbar}(\partial_t,\partial_t)
 =\Ric_{\gbar}(r\partial_r,r\partial_r)
 =r^2\Ric_{\gbar}(\partial_r,\partial_r)=r^2 A.
\]
Thus in the coordinates $(t,\omega_1,\omega_2)$, formula~\eqref{eq:ric-split} becomes
\begin{equation}\label{eq:ric-t}
 \Ric_{\gbar}=r^2 A\,\mathrm dt^2+f_1^2B_1g_1+f_2^2B_2g_2.
\end{equation}
We compare these three coefficients with those of the product metric
\begin{equation}\label{eq:product-metric}
 g_\ast=\mathrm dt^2+g_1+g_2.
\end{equation}
Take $\partial_t$ and an orthonormal basis on each unit sphere. In this basis the matrix
of $g_\ast$ is the identity, and the matrix of the Ricci tensor is
\[
 \operatorname{diag}\bigl(r^2A,\ f_1^2B_1,\ f_1^2B_1,\
                                f_2^2B_2,\ f_2^2B_2\bigr).
\]
The factors $f_i^2$ occur because a vector of unit length for $g_i$
has length $f_i$ for $\gbar$.

\medskip
\noindent\textit{Logarithmic derivatives of the initial radii.}
For a positive function $f$ of $r$, the chain rule gives
\[
 \frac{\mathrm d}{\mathrm dt}\log f(e^t)=\frac{rf'(r)}{f(r)}.
\]
This quantity equals $1$ when $f(r)=ar$. Since both $F/r$ and $G/r$
tend to $a=1/20$, we estimate how closely the logarithmic derivatives
\begin{equation}\label{eq:p}
 p_1=\frac{rF'}{F},\qquad p_2=\frac{rG'}{G}
\end{equation}
approach $1$. The rate will matter when we estimate the radial
component of the Ricci tensor.

For $G(r)=a\sqrt{1+r^2}$ we obtain from~\eqref{eq:G-derivatives}
\[
 p_2=\frac{r^2}{1+r^2}=1-\frac{1}{1+r^2}
     =1+O(e^{-2t}).
\]
For $F$, we use
\[
 1-p_1=\frac{F-rF'}{F},\qquad
 \frac{\mathrm d}{\mathrm dr}(F-rF')=-rF''.
\]
Since $F(0)=0$, integration and~\eqref{eq:F-second} give
\[
 \begin{aligned}
 F(r)-rF'(r)
 &=\int_0^r s\bigl(-F''(s)\bigr)\dd s\\
 &=\int_0^r\left(
 \frac{3s^2}{2(1+s^2)^2}
 +\frac{s^2w(s)^3}{5(1+s^2)}\right)\dd s.
 \end{aligned}
\]
Split the integral at $\sqrt r$. On $[0,\sqrt r]$ the integrand
is bounded, so this part contributes $O(\sqrt r)$.
On $[\sqrt r,r]$ we have $s^2\geq r$, so
\[
 \frac{s^2}{(1+s^2)^2}\leq\frac1r,\qquad
 w(s)^3\leq(1+\log r)^{-3/2}=(1+t)^{-3/2}.
\]
Combining the two bounds gives
\[
 0\leq F-rF'\leq C\sqrt r+Cr\bigl(r^{-1}+t^{-3/2}\bigr).
\]
Dividing by $F\geq ar$ from~\eqref{eq:F-bounds} and using $r^{-1/2}=e^{-t/2}$ gives
\[
 0\leq 1-p_1\leq C(e^{-t/2}+e^{-t}+t^{-3/2})=O(t^{-3/2}).
\]
In particular,
\begin{equation}\label{eq:p-difference}
 p_1-p_2=O(t^{-3/2}).
\end{equation}

\medskip
\noindent\textit{The change in the radial component.}
Let $A_0$ denote the radial Ricci eigenvalue for the initial radii
$F,G$. By~\eqref{ric}, we compare
\[
 A_0=-2\left(\frac{F''}{F}+\frac{G''}{G}\right),\qquad
 A=-2\left(\frac{f_1''}{f_1}+\frac{f_2''}{f_2}\right).
\]
To express the second derivatives in terms of $t$, set
\begin{equation}\label{eq:Di}
 D_i=\frac{rf_i'}{f_i},\qquad i=1,2.
\end{equation}
Differentiating with respect to $t$ gives
\[
 \dot D_i
 =r\frac{\mathrm d}{\mathrm dr}\left(\frac{rf_i'}{f_i}\right)
 =\frac{rf_i'}{f_i}+\frac{r^2f_i''}{f_i}
  -\frac{r^2(f_i')^2}{f_i^2}
 =D_i+\frac{r^2f_i''}{f_i}-D_i^2.
\]
It follows that
\begin{equation}\label{eq:second-radial}
 r^2\frac{f_i''}{f_i}=\dot D_i+D_i^2-D_i.
\end{equation}
The same identity holds for $F,G$ with $D_1,D_2$ replaced by
$p_1,p_2$. Taking logarithms in~\eqref{radii} gives
\[
 \log f_1=\log F+h(t),\qquad \log f_2=\log G-h(t).
\]
Differentiating with respect to $t$, we obtain
\begin{equation}\label{eq:D-p}
 D_1=p_1+\dot h,\qquad D_2=p_2-\dot h.
\end{equation}
Substitution into~\eqref{eq:second-radial} gives, for the first sphere,
\[
 \begin{aligned}
 r^2\left(\frac{f_1''}{f_1}-\frac{F''}{F}\right)
 &=\ddot h+(p_1+\dot h)^2-p_1^2-\dot h\\
 &=\ddot h+(2p_1-1)\dot h+(\dot h)^2.
 \end{aligned}
\]
For the second sphere,
\[
 \begin{aligned}
 r^2\left(\frac{f_2''}{f_2}-\frac{G''}{G}\right)
 &=-\ddot h+(p_2-\dot h)^2-p_2^2+\dot h\\
 &=-\ddot h-(2p_2-1)\dot h+(\dot h)^2.
 \end{aligned}
\]
Upon addition, the terms in $\ddot h$ cancel, as do the terms
$-\dot h$ and $+\dot h$. Multiplication by $-2$ gives
\begin{equation}\label{eq:ric-change}
 \boxed{\Ric_{\gbar}(\partial_t,\partial_t)-r^2A_0
 =-4(p_1-p_2)\dot h-4(\dot h)^2.}
\end{equation}
In particular, the term linear in $\dot h$ is multiplied by the small
difference $p_1-p_2$. By~\eqref{eq:p-difference} and~\eqref{slow} we have
\[
 |p_1-p_2|\,|\dot h|=O(t^{-3/2}t^{-7/8})=O(t^{-19/8}),\qquad
 (\dot h)^2=O(t^{-7/4}).
\]
The cancellation is essential because a term of order $t^{-7/8}$
alone could exceed the lower bound for $r^2A_0$ obtained below.

\medskip
\noindent\textit{Keeping the radial Ricci eigenvalue positive.}
The lower bound~\eqref{baseRic} for $A_0$ gives
\[
 r^2A_0
 \geq \frac{r^2}{(1+r^2)^2}
       +\frac{2r^2}{5(1+r^2)}w(r)^3.
\]
For $t\geq1$ we have $r^2/(1+r^2)\geq1/2$ and
\[
 1+\log(1+r^2)=1+2t+\log(1+e^{-2t})\leq 4t.
\]
Hence, by~\eqref{eq:a-w}, $w(r)^3\geq (4t)^{-3/2}$ and $r^2A_0\geq c_0t^{-3/2}$
for some $c_0>0$. To compare the error in~\eqref{eq:ric-change} with this lower bound, divide by
$t^{-3/2}$. The resulting terms satisfy
\[
 \frac{t^{-19/8}}{t^{-3/2}}=t^{-7/8}\longrightarrow0,\qquad
 \frac{t^{-7/4}}{t^{-3/2}}=t^{-1/4}\longrightarrow0.
\]
We may therefore choose $T_0$ so large, in terms
of $C_*$, that for every $t\geq T_0$,
\[
 \bigl|\Ric_{\gbar}(\partial_t,\partial_t)-r^2A_0\bigr|
 \leq \frac{c_0}{2}t^{-3/2}.
\]
It follows that $\Ric_{\gbar}(\partial_t,\partial_t)
=r^2A\geq (c_0/2)t^{-3/2}>0$.

\medskip
\noindent\textit{The angular components.}
For $i\ne j$, formulas~\eqref{eq:Di} and~\eqref{eq:second-radial}
give
\[
 \begin{aligned}
 (f_i')^2&=(f_i/r)^2D_i^2,\\
 f_if_i''&=(f_i/r)^2(\dot D_i+D_i^2-D_i),\\
 2f_if_i'\frac{f_j'}{f_j}&=2(f_i/r)^2D_iD_j.
 \end{aligned}
\]
Substituting into~\eqref{ric} yields
\[
 f_i^2B_i=1-(f_i/r)^2
 \bigl(\dot D_i+2D_i^2-D_i+2D_iD_j\bigr).
\]
Since $p_i\to1$ and $\dot h\to0$, we have $D_i=1+o(1)$
by~\eqref{eq:D-p}. To estimate $\dot D_i$, differentiate~\eqref{eq:p}
to get
\[
 \dot p_1=p_1-p_1^2+\frac{r^2F''}{F},\qquad
 \dot p_2=\frac{2r^2}{(1+r^2)^2}.
\]
Here $p_1-p_1^2=O(t^{-3/2})$ and $r/F\leq 1/a$ by~\eqref{eq:F-bounds}. Thus~\eqref{eq:F-second} gives
\[
 -\frac{r^2F''}{F}
 =\frac rF\left(\frac{3r^2}{2(1+r^2)^2}
             +\frac{r^2w(r)^3}{5(1+r^2)}\right)
 =O(t^{-3/2}).
\]
We conclude that $\dot p_1,\dot p_2\to0$. By~\eqref{slow}, the same
holds for $\dot D_1=\dot p_1+\ddot h$ and
$\dot D_2=\dot p_2-\ddot h$. Hence
\[
 \dot D_i+2D_i^2-D_i+2D_iD_j
 =3+o(1).
\]
Since $F/r,G/r\to a$ and $|h|\leq1$, formula~\eqref{radii} gives
\begin{equation}\label{eq:rho-bounds}
 \frac ae\leq\frac{f_i}{r}\leq ae+o(1),\qquad i=1,2.
\end{equation}
The lower bound uses $F,G\geq ar$ from~\eqref{eq:F-bounds} and~\eqref{base}. The upper bound gives
\[
 f_i^2B_i\geq 1-3(ae)^2-o(1).
\]
Since $a=1/20$ by~\eqref{eq:a-w}, we have $1-3(ae)^2=1-3e^2/400>0$.
Increasing $T_0$ if necessary, we obtain $f_i^2B_i\geq c_1>0$
for both $i$ and all $t\geq T_0$.

\medskip
\noindent\textit{Combining the three bounds.}
To interpret the comparison with $g_\ast$ in~\eqref{eq:product-metric}, write an arbitrary
tangent vector as $V=\tau\partial_t+V_1+V_2$, where $V_i$ is tangent
to the $i$th sphere. Evaluating~\eqref{eq:ric-t} on $V$ gives
\[
 \begin{aligned}
 g_\ast(V,V)&=\tau^2+|V_1|_{g_1}^2+|V_2|_{g_2}^2,\\
 \Ric_{\gbar}(V,V)
 &=r^2A\,\tau^2+f_1^2B_1|V_1|_{g_1}^2+f_2^2B_2|V_2|_{g_2}^2\\
 &\geq \frac{c_0}{2}t^{-3/2}\tau^2
       +c_1\bigl(|V_1|_{g_1}^2+|V_2|_{g_2}^2\bigr)\\
 &\geq c\,t^{-3/2}g_\ast(V,V),
 \end{aligned}
\]
where $c=\min\{c_0/2,c_1\}$ and we used $t^{-3/2}\leq1$ for $t\geq1$.
Since this holds for every $V$, we have proved
\begin{equation}\label{margin}
 \Ric_{\gbar}\geq c\,t^{-3/2}g_\ast\qquad (t\geq T_0).
\end{equation}
For $t\leq T_0$ the metric agrees with the initial metric, whose
Ricci curvature is positive by~\eqref{eq:base-positive}.

\medskip
\noindent\textit{The rescaled metric.}
Finally, introduce the rescaled radii
\begin{equation}\label{eq:rho}
 \rho_i(t)=\frac{f_i(r)}{r}=e^{-t}f_i(e^t),
 \qquad i=1,2.
\end{equation}
Since $\mathrm dr=r\,\mathrm dt$, we have
\begin{equation}\label{eq:H0}
 H_0=e^{-2t}\gbar
 =\mathrm dt^2+\rho_1^2g_1+\rho_2^2g_2.
\end{equation}
The same vector $V$ now has squared length
\[
 H_0(V,V)=\tau^2+\rho_1^2|V_1|_{g_1}^2
                 +\rho_2^2|V_2|_{g_2}^2.
\]
The upper and lower bounds on $\rho_i$ in~\eqref{eq:rho-bounds}
give a constant $C\geq1$ such that
\begin{equation}\label{eq:H0-bounds}
 C^{-1}g_\ast\leq H_0\leq Cg_\ast
 \qquad (t\geq T_0).
\end{equation}
Differentiating~\eqref{eq:rho} and using~\eqref{eq:Di}, we obtain
\begin{equation}\label{eq:rho-derivatives}
 \dot\rho_i=(D_i-1)\rho_i,\qquad
 \ddot\rho_i=\bigl(\dot D_i+(D_i-1)^2\bigr)\rho_i.
\end{equation}
Thus $\rho_i$ and their first two derivatives are uniformly bounded.
For the product metric $g_\ast$, the covariant derivatives of
$\mathrm dt^2,g_1,g_2$ vanish. Only the coefficients $\rho_i^2$ contribute
to the derivatives of $H_0$. This gives a uniform $C^2(g_\ast)$
bound for $H_0$. The curvature estimate~\eqref{margin} concerns
the original metric $\gbar$.

\subsection{Harmonic modes}\label{sec:modes}

\noindent\textit{Estimates for the angular factors.}
On the $i$th unit sphere, let $\theta_i$ denote the colatitude,
measured from the north pole. For each integer $k\geq1$, set
\begin{equation}\label{eq:spherical-mode}
 F_{i,k}=P_k(\cos\theta_i),
\end{equation}
where $P_k$ is the Legendre polynomial of degree $k$ normalized by
$P_k(1)=1$. We regard $F_{i,k}$ as a function on the product by
letting it be independent of $t$ and of the other sphere.
We shall use the identities
\begin{equation}\label{zonal}
 \Delta_{g_i}F_{i,k}=-k(k+1)F_{i,k},\qquad
 \|F_{i,k}\|_\infty=1,\qquad
 \int_{\Sph^2}F_{i,k}^2\dd A_i=\frac{4\pi}{2k+1},
\end{equation}
where $\dd A_i$ is the area element of the unit sphere with metric $g_i$.

To correct the metric during a transfer, we need a uniform
lower bound on the gradient of the dominant mode. The key point
is that $k|F_{i,k}|$ and $|\nabla_{g_i}F_{i,k}|$ cannot both be
small at the same point. Since $F_{i,k}$ depends only on
$\theta_i$, setting $z=\cos\theta_i$ gives
\[
 |\nabla_{g_i}F_{i,k}|^2
 =(\partial_{\theta_i}F_{i,k})^2
 =(1-z^2)P_k'(z)^2.
\]
Put $\lambda=k(k+1)$ and introduce the function
\[
 E(z)=(1-z^2)P_k'(z)^2+\lambda P_k(z)^2.
\]
Legendre's equation gives
\[
 E'(z)=2zP_k'(z)^2,\qquad
 \big((1-z^2)E(z)\big)'=-2\lambda zP_k(z)^2.
\]
The first identity implies that $E$ attains its minimum
at zero, while integration of the second identity over
$[0,1]$ yields
\[
 E(0)=2\lambda\int_0^1 zP_k(z)^2\dd z.
\]
By parity and~\eqref{zonal},
\[
 M=\int_0^1 P_k(z)^2\dd z=\frac1{2k+1}.
\]
Since $P_k^2\leq1$, the interval $[0,M/2]$ contributes at most
$M/2$ to the integral. At least $M/2$ therefore comes from
$[M/2,1]$, where $z\geq M/2$. Hence
\[
 E(0)\geq
 2\lambda\frac M2\int_{M/2}^1P_k(z)^2\dd z
 \geq\frac{\lambda M^2}{2}.
\]
Thus, for $z=\cos\theta_i$,
\begin{equation}\label{zonalmin}
 |\nabla_{g_i}F_{i,k}|^2+k(k+1)F_{i,k}^2
 =E(z)\geq\frac{k(k+1)}{2(2k+1)^2}
 \geq\frac19.
\end{equation}
We also have
\begin{equation}\label{eq:angular-C3}
 \|F_{i,k}\|_{C^3(g_i)}\leq Ck^6
\end{equation}
by applying Markov's polynomial inequality three times
to $P_k$ and composing with the smooth height function
on the sphere.

\medskip
\noindent\textit{The radial equation.}
Recall from~\eqref{eq:rho} that $\rho_i=f_i/r$.
By~\eqref{eq:radii-product}, the quantity
\begin{equation}\label{eq:J}
 J=\rho_1^2\rho_2^2=\left(\frac{FG}{r^2}\right)^2
\end{equation}
is independent of $h$, as is the radial part of the Laplacian.
Indeed, by~\eqref{eq:H0} the volume density of $\gbar=e^{2t}H_0$
relative to $g_\ast$ is $e^{5t}J$, and the inverse metric is
$e^{-2t}H_0^{-1}$. The divergence formula therefore gives
\begin{equation}\label{eq:laplace-background}
 e^{2t}\Delta_{\gbar}
 =\frac{1}{e^{3t}J}\partial_t(e^{3t}J\partial_t)
 +\rho_1^{-2}\Delta_{g_1}
 +\rho_2^{-2}\Delta_{g_2}.
\end{equation}
For a mode $u=Y(t)F_{i,k}$, the radial derivative acts only on
$Y$ and the angular Laplacian acts only on $F_{i,k}$.
By~\eqref{eq:laplace-background} and~\eqref{zonal}, $\Delta_{\gbar}u=0$ is equivalent to
\begin{equation}\label{rad}
 \ddot Y+q\dot Y=\Lambda_{i,k}Y,\qquad
 q=3+\frac{\dot J}{J},\qquad
 \Lambda_{i,k}=\frac{k(k+1)}{\rho_i^2}.
\end{equation}
Logarithmically differentiating~\eqref{eq:J} and using~\eqref{eq:p} gives
\begin{equation}\label{eq:q-limit}
 q(t)=3+2(p_1+p_2-2)\longrightarrow3
 \qquad\text{as }t\to\infty.
\end{equation}
We saw above that $\dot p_i\to0$. To bound $\ddot p_i$, note that
$r^2 F''/F$ is the product of $r/F$ and a bounded function with bounded
$t$-derivative by~\eqref{eq:F-second}. Since
$\partial_t(r/F)=(1-p_1)r/F$ is bounded, differentiating the
formulas for $\dot p_i$ gives $\ddot p_i=O(1)$. Thus, increasing
$T_0$ if necessary, we have
\begin{equation}\label{eq:q-bounds}
 2\leq q\leq4,\qquad |\dot q|+|\ddot q|\leq C
 \qquad(t\geq T_0).
\end{equation}

\medskip
\noindent\textit{Choice of the radial solutions.}
The first mode in the construction is $y(r)F_{2,1}$, where
$F_{2,1}=\cos\theta_2$ by~\eqref{eq:spherical-mode}.
We choose the second sphere because its radius remains positive
at $r=0$. In the original variable $r$ the equation and the
initial conditions are
\begin{equation}\label{eq:initial-y}
 (f_1^2f_2^2 y')'=2f_1^2y,\qquad y(0)=1,\qquad y'(0)=0.
\end{equation}
Near zero, $f_1=F$ and $f_2=G$ by~\eqref{radii}. Thus
$f_1^2f_2^2=r^2(a^2+O(r^2))$ by~\eqref{base}. The indicial
equation is $\mu(\mu+1)=0$, and the root $\mu=0$ gives a unique
analytic solution with $y(0)=1$. The coefficients in
\eqref{eq:initial-y} are even, so $y(-r)$ is the same solution.
Hence $y$ extends smoothly across the core as a radial function.
Integrating~\eqref{eq:initial-y} from $0$ to $r$ gives
\[
 f_1(r)^2f_2(r)^2y'(r)=2\int_0^r f_1(s)^2y(s)\dd s.
\]
Thus $y'(r)>0$ as long as $y$ is positive on $[0,r]$.
Since $y(0)=1$, the solution cannot have a first zero.
It follows that $y$ is positive and increasing for all $r>0$.

In the variable $t=\log r$, the regular solution of~\eqref{eq:initial-y}
gives the radial amplitude
\begin{equation}\label{eq:Y21}
 Y_{2,1}(t)=y(e^t).
\end{equation}
For each of the other modes we choose the solution $Y_{i,k}$
of~\eqref{rad} with initial data
\begin{equation}\label{eq:mode-data}
 Y_{i,k}(T_0)=1,\qquad \dot Y_{i,k}(T_0)=k
 \qquad ((i,k)\ne(2,1)).
\end{equation}

\medskip
\noindent\textit{Growth of the radial amplitudes.}
For each solution, including $Y_{2,1}$, we claim that its
logarithmic derivative $P$ satisfies
\begin{equation}\label{riccati}
 P=\frac{\dot Y}{Y},\qquad
 \dot P=\Lambda_{i,k}-qP-P^2,\qquad
 ck\leq P\leq Ck\qquad(t\geq T_0).
\end{equation}
Indeed, wherever $Y>0$, differentiating $\dot Y/Y$ and using
\eqref{rad} gives the stated differential equation.
The bounds on $\rho_i$ in~\eqref{eq:rho-bounds}
and the formula for $\Lambda_{i,k}$ in~\eqref{rad}
give constants $c_1,C_1>0$, independent of $i$ and $k$, such that
\begin{equation}\label{eq:Lambda-bounds}
 c_1k^2\leq\Lambda_{i,k}\leq C_1k^2.
\end{equation}
Choose $0<c<1<C$ so that $4c+c^2<c_1$ and $C^2>C_1$.
Decreasing $c$ and increasing $C$ if necessary, we may also
assume that $\dot Y_{2,1}(T_0)/Y_{2,1}(T_0)$ lies in $[c,C]$.
For all other modes, \eqref{eq:mode-data} gives $P(T_0)=k$.
Using~\eqref{eq:q-bounds} and~\eqref{eq:Lambda-bounds} at the endpoints of
$[ck,Ck]$, we obtain
\[
 \begin{aligned}
 P=ck &\quad\Longrightarrow\quad
 \dot P\geq(c_1-4c-c^2)k^2>0,\\
 P=Ck &\quad\Longrightarrow\quad
 \dot P\leq(C_1-C^2)k^2<0.
 \end{aligned}
\]
Thus $P$ cannot leave this interval while $Y>0$. Since
$\dot Y=PY>0$ there, $Y$ stays positive and~\eqref{riccati}
holds for all $t\geq T_0$.

Finally, differentiating $\Lambda_{i,k}$ in~\eqref{rad} and using
\eqref{eq:rho-derivatives} and~\eqref{eq:Lambda-bounds}, we obtain
\[
 \dot\Lambda_{i,k}=-2(D_i-1)\Lambda_{i,k},
 \qquad |\dot\Lambda_{i,k}|\leq Ck^2.
\]
Differentiating the equation for $P$ in~\eqref{riccati} gives
\[
 \ddot P=\dot\Lambda_{i,k}-\dot qP-(q+2P)\dot P.
\]
Using~\eqref{eq:q-bounds} and~\eqref{riccati} first in the equation
for $\dot P$ and then in its derivative, we obtain
\begin{equation}\label{eq:slope-bounds}
 |\dot P|\leq Ck^2,\qquad |\ddot P|\leq Ck^3.
\end{equation}

\section{One transfer between consecutive degrees}\label{sec:transfer}

\subsection{Crossing of two modes}

In each transfer described in Section~\ref{sec:idea}, we pass from the
harmonic mode $Y(t)F_{i,k}$ to $Z(t)F_{j,k'}$ on the other
sphere. Here $i,j\in\{1,2\}$, $i\ne j$, and $k,k'$ are the
positive degrees of the spherical harmonics in~\eqref{eq:spherical-mode}.
For example, the step from degree two on the first sphere to
degree one on the second corresponds to
\[
 (i,k)=(1,2),\qquad (j,k')=(2,1).
\]
We choose the radii so that the ratio $Z/Y$ increases rapidly
near the midpoint of the transfer, even when the degree decreases.
Normalizing $Z$ to agree with $Y$ at the midpoint then allows
us to introduce the second mode while $Z$ is much smaller than
$Y$ and remove the first once $Y$ is much smaller than $Z$.

Since $k'=k\pm1$, the two degrees satisfy
\begin{equation}\label{eq:degrees}
 K=\max\{k,k'\}\geq2,\qquad
 \min\{k,k'\}=K-1\geq K/2.
\end{equation}
All constants below are independent of the degrees, the location
and length of the transfer interval, and the positive multipliers
used to normalize the modes.

\medskip
\noindent\textit{The interval of the transfer.}
In the variable $t=\log r$ from~\eqref{radii}, consider an interval
$[s_0,s_0+\ell]$ with $s_0\ge T_0$. We write $\widehat t$
for the normalized variable and $t_*$ for the midpoint,
\begin{equation}\label{eq:transfer-time}
 \widehat t=\frac{t-s_0}{\ell},\qquad
 t=s_0+\ell\widehat t,\qquad t_*=s_0+\ell/2.
\end{equation}
Thus $\widehat t$ runs from $0$ to $1$, with $\widehat t=1/2$
at the midpoint. A length of $1/12$ in $\widehat t$ corresponds
to $\ell/12$ in $t$, which accounts for the factor $\ell$ in
the exponential estimates below. Dots denote $t$-derivatives.

\medskip
\noindent\textit{Choosing the radii of the two spheres.}
By~\eqref{eq:rho} and~\eqref{rad}, the coefficients on the
right-hand sides of the radial equations for $Y$ and $Z$ are
\[
 \Lambda_{i,k}=\frac{k(k+1)}{\rho_i^2},\qquad
 \Lambda_{j,k'}=\frac{k'(k'+1)}{\rho_j^2},
 \qquad \rho_i=\frac{f_i}{r},\quad \rho_j=\frac{f_j}{r}.
\]
In the example $2\to1$ above, these coefficients are $6/\rho_1^2$
and $2/\rho_2^2$. The second exceeds the first when
$\rho_1/\rho_2>\sqrt{3}$. This example explains the choice
of sign in~\eqref{radii}. Where $h\ne0$ we increase the
coefficient of $g_i$ relative to its value at $h=0$ and
decrease that of $g_j$.

Fix a smooth function $\phi$ with compact support in $(0,1)$,
$0\leq\phi\leq1$, and $\phi=1$ on $[1/4,3/4]$. On every transfer
interval set
\begin{equation}\label{eq:sign}
 h(t)=
 \begin{cases}
  \phantom{-}\phi(\widehat t),& i=1,\\
  -\phi(\widehat t),& i=2.
 \end{cases}
\end{equation}
The chain rule gives
\begin{equation}\label{eq:h-derivatives}
 |\dot h(t)|\leq\frac{\|\phi'\|_\infty}{\ell},\qquad
 |\ddot h(t)|\leq\frac{\|\phi''\|_\infty}{\ell^2}.
\end{equation}
Section~\ref{sec:times} verifies~\eqref{slow} for the lengths
and starting points in~\eqref{times} and~\eqref{profile}.

On the middle half $1/4\leq\widehat t\leq3/4$,
\eqref{eq:sign} and~\eqref{eq:radii-product} give
\[
 \frac{\rho_i}{\rho_j}=\frac{f_i}{f_j}
 =\begin{cases}
   e^2 F(r)/G(r),& (i,j)=(1,2),\\
   e^2 G(r)/F(r),& (i,j)=(2,1).
  \end{cases}
\]
Both expressions tend to $e^2$ as $r\to\infty$, since
$F(r)/r,G(r)/r\to a>0$ by~\eqref{base}. We henceforth take $s_0$
large enough that $\rho_i/\rho_j\geq4$ throughout the middle
half. This choice is independent of $\ell$, since $r\geq e^{s_0}$.

If the degree increases, then $k'(k'+1)/[k(k+1)]>1$. If it
decreases, then $k'=k-1$ and
\[
 \frac{k'(k'+1)}{k(k+1)}
 =\frac{k-1}{k+1}\geq\frac13,
\]
where equality occurs for the step $2\to1$. In either case,
\[
 \frac{\Lambda_{j,k'}}{\Lambda_{i,k}}
 =\frac{k'(k'+1)}{k(k+1)}
    \left(\frac{\rho_i}{\rho_j}\right)^2
 \geq\frac{16}{3}.
\]
Using $\Lambda_{i,k}\geq c_1k^2$ from~\eqref{eq:Lambda-bounds}
and $k\geq K/2$ from~\eqref{eq:degrees}, we obtain
\begin{equation}\label{eq:gap-Lambda}
 \Lambda_{j,k'}-\Lambda_{i,k}
 \geq\frac{13}{3}\Lambda_{i,k}
 \geq\frac{13c_1}{12}K^2=:c_0K^2.
\end{equation}

\medskip
\noindent\textit{Comparing the growth rates of the radial amplitudes.}
We use the positive solutions $Y_{i,k}$ and $Y_{j,k'}$
of~\eqref{rad} from Section~\ref{sec:modes}, normalized as
in~\eqref{eq:Y21} and~\eqref{eq:mode-data}. For the first
transfer we take $Y=Y_{2,1}$. Thereafter $Y$ is the multiple of
$Y_{i,k}$ fixed by the preceding transfer. Keeping $Y$ unchanged,
we normalize the second amplitude at the midpoint $t_*$
in~\eqref{eq:transfer-time} by setting
\begin{equation}\label{eq:crossing}
 Z(t)=\frac{Y(t_*)}{Y_{j,k'}(t_*)}\,Y_{j,k'}(t).
\end{equation}
This ensures $Z(t_*)=Y(t_*)$ and leaves the logarithmic
derivative of the second amplitude unchanged. To see that
$Z$ overtakes $Y$ at $t_*$, we compare the logarithmic derivatives
\begin{equation}\label{eq:slopes}
 P=\frac{\dot Y}{Y},\qquad Q=\frac{\dot Z}{Z},\qquad
 \Gamma=Q-P=\frac{\mathrm d}{\mathrm dt}\log\frac{Z}{Y}.
\end{equation}
By~\eqref{riccati}, $P$ and $Q$ satisfy equations with the
same coefficient $q$ from~\eqref{rad},
\[
 \dot P=\Lambda_{i,k}-qP-P^2,\qquad
 \dot Q=\Lambda_{j,k'}-qQ-Q^2.
\]
Subtracting the first equation from the second and using
$Q^2-P^2=(Q+P)(Q-P)$, we obtain
\begin{equation}\label{eq:Gamma}
 \dot\Gamma
 =\Lambda_{j,k'}-\Lambda_{i,k}-(P+Q+q)\Gamma.
\end{equation}
The positive difference in~\eqref{eq:gap-Lambda} need not
make $\Gamma$ positive immediately. We estimate the time
needed for $\Gamma$ to reach a fixed positive multiple of $K$.
By~\eqref{riccati}, $0<P\leq Ck$ and $0<Q\leq Ck'$.
Together with $2\leq q\leq4$ from~\eqref{eq:q-bounds}, this gives
a constant $C_0$ independent of the degrees such that
\begin{equation}\label{eq:Gamma-bound}
 0<P+Q+q\leq C_0K,\qquad |\Gamma|\leq C_0K.
\end{equation}
Let $\delta=c_0/(2C_0)$. Whenever $\Gamma\leq\delta K$ on the
middle half, \eqref{eq:Gamma}, \eqref{eq:gap-Lambda} and the positivity of $P+Q+q$ give
\[
 \begin{aligned}
 \dot\Gamma
 &\geq c_0K^2-(P+Q+q)\delta K\\
 &\geq c_0K^2-C_0\delta K^2
 =\frac{c_0}{2}K^2.
 \end{aligned}
\]
If $\Gamma<\delta K$ at $\widehat t=1/4$, then
$\delta K-\Gamma\leq(C_0+\delta)K$ by~\eqref{eq:Gamma-bound}.
As long as we remain in the middle half, the time needed to
reach $\delta K$ is therefore at most
\[
 \frac{(C_0+\delta)K}{(c_0/2)K^2}
 =\frac{C_2}{K},\qquad C_2=\frac{2(C_0+\delta)}{c_0},
\]
whereas the time from $\widehat t=1/4$ to $\widehat t=1/3$
is $\ell/12$ by~\eqref{eq:transfer-time}. To allow enough time
for every degree, it suffices to impose
\begin{equation}\label{eq:length}
 \ell\geq 12C_2.
\end{equation}

Since $\dot\Gamma>0$ at $\Gamma=\delta K$, a downward
crossing is impossible on the middle half. Thus
$\Gamma\geq\delta K$ for $1/3\leq\widehat t\leq3/4$,
regardless of its initial value at $\widehat t=1/4$.

\medskip
\noindent\textit{The crossing and the two cutoff intervals.}
By~\eqref{eq:slopes},
\[
 \frac{\mathrm d}{\mathrm dt}\left(\frac ZY\right)
 =\Gamma\frac ZY\geq\delta K\frac ZY>0
 \qquad(1/3\leq\widehat t\leq3/4).
\]
Within this interval, $Z/Y$ increases through one at $t_*$
by~\eqref{eq:crossing}. Thus $Z<Y$ before the crossing and
$Y<Z$ afterwards. We compare only the radial amplitudes,
since the spherical harmonics may change sign and vanish
at different points.

For $1/3\leq\widehat t\leq5/12$, we have
$t_*-t=\ell(1/2-\widehat t)\geq\ell/12$. Integrating backwards
from the crossing, where $\log(Z/Y)=0$, yields
\[
 \log\frac{Z(t)}{Y(t)}
 =-\int_t^{t_*}\Gamma(s)\dd s
 \leq-\delta K(t_*-t)\leq-\frac{\delta K\ell}{12}.
\]
Similarly, for $7/12\leq\widehat t\leq2/3$, we have
$t-t_*\geq\ell/12$, and hence
\[
 \log\frac{Y(t)}{Z(t)}
 =-\int_{t_*}^t\Gamma(s)\dd s
 \leq-\delta K(t-t_*)\leq-\frac{\delta K\ell}{12}.
\]
With $b_0=\delta/12$, the estimates for the transfer become
\begin{equation}\label{ratios}
 \begin{aligned}
 \frac{\mathrm d}{\mathrm dt}\log\frac{Z}{Y}
   &\geq\delta K
   &&(1/3\leq\widehat t\leq 2/3),\\
 \frac{Z}{Y}&\leq e^{-b_0K\ell}
   &&(1/3\leq\widehat t\leq 5/12),\\
 \frac{Y}{Z}&\leq e^{-b_0K\ell}
   &&(7/12\leq\widehat t\leq 2/3).
 \end{aligned}
\end{equation}

\begin{figure}[htbp]
\centering
\includegraphics[width=.89\linewidth]{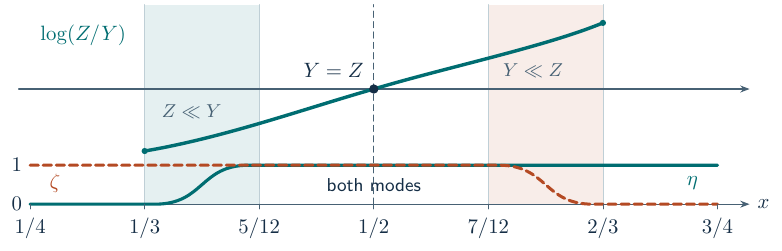}
\caption[One transfer between consecutive degrees]{The upper panel
illustrates $\log(Z/Y)$ crossing zero at $\widehat t=1/2$
by~\eqref{eq:crossing}. The lower panel shows the cutoffs
in~\eqref{eq:cutoffs}. In the left strip $\eta$ introduces
the second mode while $Z\ll Y$. In the right strip $\zeta$
removes the first mode while $Y\ll Z$.}
\label{fig:transfer}
\end{figure}

The last two estimates in~\eqref{ratios} determine where
the cutoffs will vary. Choose a smooth nondecreasing function
$\eta$ with $\operatorname{supp}\eta'\subset(1/3,5/12)$ and
let $\zeta$ be its reflection. We require
\begin{equation}\label{eq:cutoffs}
 \begin{gathered}
 \eta(\widehat t)=0\quad(\widehat t\leq1/3),\qquad
 \eta(\widehat t)=1\quad(\widehat t\geq5/12),\\
 \zeta(\widehat t)=\eta(1-\widehat t).
 \end{gathered}
\end{equation}
Thus the reflected cutoff $\zeta$ decreases from one to zero
in $(7/12,2/3)$. Set
\begin{equation}\label{mix}
 u=\zeta(\widehat t)Y(t)F_{i,k}
   +\eta(\widehat t)Z(t)F_{j,k'}.
\end{equation}
Equivalently,
\begin{equation}\label{eq:pieces}
 u=
 \begin{cases}
 YF_{i,k},
 & 0\leq\widehat t\leq1/3,\\
 YF_{i,k}+\eta ZF_{j,k'},
 & 1/3<\widehat t<5/12,\\
 YF_{i,k}+ZF_{j,k'},
 & 5/12\leq\widehat t\leq7/12,\\
 \zeta YF_{i,k}+ZF_{j,k'},
 & 7/12<\widehat t<2/3,\\
 ZF_{j,k'},
 & 2/3\leq\widehat t\leq1.
 \end{cases}
\end{equation}
Near the crossing both cutoffs equal one, so $u$ is the sum
of two $\gbar$-harmonic modes. The metric requires correction
only in the two shaded strips in Figure~\ref{fig:transfer}.
By~\eqref{ratios}, each cutoff varies only where the amplitude
of the affected mode is exponentially smaller than that of
the other mode. For a related use of mode transfers in elliptic
localization, see~\cite[Section~2]{KLP}.

\subsection{The error introduced by the cutoffs}

We now modify $\gbar$ on the two cutoff intervals to make $u$
in~\eqref{mix} harmonic. Recall from~\eqref{eq:H0} that
\[
 \gbar=e^{2t}H_0,\qquad
 H_0=\mathrm dt^2+\rho_1^2g_1+\rho_2^2g_2.
\]
We seek a metric $g$ of the form
\begin{equation}\label{eq:H}
 g=e^{2t}H,\qquad \Delta_g u=0,
\end{equation}
with $H-H_0$ small in the $C^2(g_\ast)$ norm.

\medskip
\noindent\textit{The equation in divergence form.}
For the gradient and divergence with respect to the product metric
$g_\ast$ in~\eqref{eq:product-metric}, we write
\begin{equation}\label{eq:cylinder}
 \nabla_\ast=\nabla_{g_\ast},\qquad
 \diver_\ast=\diver_{g_\ast}.
\end{equation}
We use $g_\ast$ to identify symmetric bilinear forms with
self-adjoint endomorphisms. In a $g_\ast$-orthonormal
frame, $H$ is a symmetric positive definite matrix that may
depend on both the radial and the angular variables. All
determinants and inverses below are computed in such a frame.

Since the dimension is five, the volume element and the inverse
metric are given by
\[
 \mathrm d V_g=e^{5t}(\det H)^{1/2}\dd V_{g_\ast},
 \qquad g^{-1}=e^{-2t}H^{-1}.
\]
It follows from the divergence form of the Laplace--Beltrami
operator in~\eqref{eq:laplace} that
\begin{equation}\label{eq:laplace-H}
 \Delta_g u
 =\frac{1}{e^{5t}(\det H)^{1/2}}\,
 \diver_\ast\!\left(
 e^{3t}(\det H)^{1/2}H^{-1}\nabla_\ast u\right).
\end{equation}
We collect the factors depending on $H$ in the matrix
\begin{equation}\label{eq:B}
 B=(\det H)^{1/2}H^{-1}.
\end{equation}
Since $\det B=(\det H)^{5/2}\det(H^{-1})=(\det H)^{3/2}$,
we obtain
\begin{equation}\label{density}
 \Delta_g u=0
 \iff \diver_\ast(e^{3t}B\nabla_\ast u)=0,
 \qquad H=(\det B)^{1/3}B^{-1}.
\end{equation}
For a given $u$, the divergence equation is linear in $B$.
Once we have found a symmetric positive definite solution $B$,
we recover the metric from
\begin{equation}\label{eq:recover}
 g=e^{2t}(\det B)^{1/3}B^{-1}.
\end{equation}

In a frame adapted to the radial direction and the two spheres,
\[
 H_0=\operatorname{diag}
 \bigl(1,\rho_1^2\mathrm{Id}_2,\rho_2^2\mathrm{Id}_2\bigr).
\]
Thus $(\det H_0)^{1/2}=\rho_1^2\rho_2^2=J$ by~\eqref{eq:J}.
Applying~\eqref{eq:B} to $H_0$ gives
\begin{equation}\label{eq:B0}
 B_0=JH_0^{-1}
 =\operatorname{diag}
 \bigl(J,\rho_2^2\mathrm{Id}_2,\rho_1^2\mathrm{Id}_2\bigr).
\end{equation}
In particular, the radial coefficient $J=(FG/r^2)^2$ is
independent of $h$. Writing $B=B_0+S$, we see from~\eqref{density}
that the correction $S$ must satisfy
\begin{equation}\label{eq:cancel}
 \diver_\ast(e^{3t}S\nabla_\ast u)
 =-\diver_\ast(e^{3t}B_0\nabla_\ast u).
\end{equation}

\medskip
\noindent\textit{The error on the first cutoff interval.}
For $1/3\leq\widehat t\leq5/12$, \eqref{eq:pieces}
and~\eqref{ratios} give
\[
 u=Y(t)F_{i,k}+\eta(\widehat t)Z(t)F_{j,k'},
 \qquad \frac{Z(t)}{Y(t)}\leq e^{-b_0K\ell}.
\]
We abbreviate $\eta(\widehat t)$ to $\eta$. The derivatives
with respect to $t$ follow from~\eqref{eq:transfer-time},
\begin{equation}\label{eq:cutoff-derivatives}
 \dot\eta=\frac{\eta'(\widehat t)}{\ell},\qquad
 \ddot\eta=\frac{\eta''(\widehat t)}{\ell^2}.
\end{equation}
Both modes $YF_{i,k}$ and $ZF_{j,k'}$ are
$\gbar$-harmonic. Thus $YF_{i,k}$ contributes nothing to
$\Delta_{\gbar}u$, and the angular derivatives commute with
multiplication by $\eta$. Applying~\eqref{eq:laplace-background}
and~\eqref{zonal}, we obtain
\begin{align*}
 e^{2t}\Delta_{\gbar}u
 &=\left[
   \frac{\mathrm d^2}{\mathrm dt^2}(\eta Z)
   +q\frac{\mathrm d}{\mathrm dt}(\eta Z)
   -\Lambda_{j,k'}\eta Z
   \right]F_{j,k'}\\
 &=\eta\bigl(\ddot Z+q\dot Z-\Lambda_{j,k'}Z\bigr)F_{j,k'}
   +\bigl[(\ddot\eta+q\dot\eta)Z+2\dot\eta\,\dot Z\bigr]F_{j,k'}.
\end{align*}
The first term in the last line vanishes by~\eqref{rad}.
Since $Q=\dot Z/Z$ by~\eqref{eq:slopes}, we are left with
\[
 e^{2t}\Delta_{\gbar}u
 =Z\bigl[\ddot\eta+(q+2Q)\dot\eta\bigr]F_{j,k'}.
\]
Multiplying by $e^{3t}J$ and applying~\eqref{eq:laplace-H}
with $H=H_0$ and $B_0$ as in~\eqref{eq:B0}, we obtain
\begin{equation}\label{eq:cutoff-error}
 \begin{aligned}
 \diver_\ast(e^{3t}B_0\nabla_\ast u)
 &=e^{5t}J\Delta_{\gbar}u\\
 &=e^{3t}JZ\bigl[\ddot\eta+(q+2Q)\dot\eta\bigr]F_{j,k'}.
 \end{aligned}
\end{equation}

\medskip
\noindent\textit{Cancellation of the error.}
The angular dependence in~\eqref{eq:cutoff-error} enters
only through $F_{j,k'}$. By~\eqref{zonal},
\[
 \diver_\ast(\nabla_\ast F_{j,k'})
 =\Delta_{g_j}F_{j,k'}=-k'(k'+1)F_{j,k'}.
\]
The coefficient of $F_{j,k'}$ depends only on $t$, so its
gradient is orthogonal to the tangential vector field
$\nabla_\ast F_{j,k'}$. The product rule gives
\begin{align*}
 &\diver_\ast\!\left(
 e^{3t}\frac{JZ}{k'(k'+1)}
 \bigl[\ddot\eta+(q+2Q)\dot\eta\bigr]\nabla_\ast F_{j,k'}
 \right)\\
 &\qquad=-e^{3t}JZ\bigl[\ddot\eta+(q+2Q)\dot\eta\bigr]F_{j,k'}.
\end{align*}
This is the negative of the error in~\eqref{eq:cutoff-error}.
To satisfy~\eqref{eq:cancel}, it therefore suffices to find
a small symmetric matrix $S$ such that
\begin{equation}\label{eq:first-correction}
 S\nabla_\ast u
 =\frac{JZ}{k'(k'+1)}
   \bigl[\ddot\eta+(q+2Q)\dot\eta\bigr]\nabla_\ast F_{j,k'}.
\end{equation}

On the second cutoff interval, $7/12\leq\widehat t\leq2/3$,
\eqref{eq:pieces} and~\eqref{ratios} give
\[
 u=ZF_{j,k'}+\zeta YF_{i,k},\qquad
 \frac{Y}{Z}\leq e^{-b_0K\ell}.
\]
Here the cutoff multiplies $YF_{i,k}$. Interchanging the two modes
in the preceding calculation and using $P=\dot Y/Y$
from~\eqref{eq:slopes}, we obtain the corresponding condition
\begin{equation}\label{eq:second-correction}
 S\nabla_\ast u
 =\frac{JY}{k(k+1)}
   \bigl[\ddot\zeta+(q+2P)\dot\zeta\bigr]\nabla_\ast F_{i,k}.
\end{equation}
In each equation, only the mode affected by the cutoff
contributes to the right-hand side. Both modes contribute
to $\nabla_\ast u$. We exploit this difference to make $S$
small.

\subsection{The metric correction and its size}

On the first cutoff interval, the factor $Z$
in~\eqref{eq:first-correction} may be large. The quantity
controlled by~\eqref{ratios} is the ratio $Z/Y$.
Dividing~\eqref{eq:first-correction} by $Y$ and
using $\dot Y=PY$ and $\dot Z=QZ$ from~\eqref{eq:slopes},
we obtain the equation $SX=W$ with
\begin{equation}\label{eq:XW}
 \begin{aligned}
 X&=\frac{\nabla_\ast u}{Y}
    =P F_{i,k}\partial_t+\nabla_\ast F_{i,k}\\
  &\qquad+\frac ZY\Bigl[
       (\dot\eta+\eta Q)F_{j,k'}\partial_t
       +\eta\nabla_\ast F_{j,k'}\Bigr],\\
 W&=\frac ZY\,\frac{J}{k'(k'+1)}
       \bigl[\ddot\eta+(q+2Q)\dot\eta\bigr]\nabla_\ast F_{j,k'}.
 \end{aligned}
\end{equation}
All inner products, norms and covariant derivatives below
are taken with respect to $g_\ast$ as in~\eqref{eq:cylinder}.

\medskip
\noindent\textit{A lower bound for $|X|$.}
To solve $SX=W$ with $S$ small, we must keep $X$ away from
zero. In~\eqref{eq:XW} the first two terms of $X$ are
orthogonal, one radial and the other tangent to the $i$th
sphere. As $F_{i,k}$ depends only on this sphere,
$|\nabla_\ast F_{i,k}|=|\nabla_{g_i}F_{i,k}|_{g_i}$.
Using $P\geq ck$ from~\eqref{riccati}, $k(k+1)\leq2k^2$
and~\eqref{zonalmin}, we obtain
\begin{equation}\label{eq:X-leading}
 \begin{aligned}
 \bigl|P F_{i,k}\partial_t+\nabla_\ast F_{i,k}\bigr|^2
 &=P^2F_{i,k}^2+|\nabla_\ast F_{i,k}|^2\\
 &\geq\min\{c^2/2,1\}
 \bigl(k(k+1)F_{i,k}^2+|\nabla_\ast F_{i,k}|^2\bigr)\\
 &\geq\tfrac19\min\{c^2/2,1\}>0.
 \end{aligned}
\end{equation}
In particular, at a zero of $F_{i,k}$ the angular derivative
provides the required lower bound.

The remaining terms in $X$ and the whole of $W$ contain the factor
$Z/Y$. To estimate their derivatives, recall from~\eqref{eq:slopes} that
$\Gamma=Q-P$. We have
\[
 \frac{\mathrm d}{\mathrm dt}\left(\frac ZY\right)
 =\Gamma\frac ZY,\qquad
 \frac{\mathrm d^2}{\mathrm dt^2}\left(\frac ZY\right)
 =(\dot\Gamma+\Gamma^2)\frac ZY.
\]
With $K$ as in~\eqref{eq:degrees}, the bounds~\eqref{riccati}
and~\eqref{eq:slope-bounds} give $|\Gamma|\leq CK$ and
$|\dot\Gamma|\leq CK^2$. Hence~\eqref{ratios} gives
\begin{equation}\label{eq:ratio-derivatives}
 \left|\partial_t^m\left(\frac ZY\right)\right|
 \leq CK^m e^{-b_0K\ell},\qquad m=0,1,2.
\end{equation}
For $\ell\geq1$ the first four $t$-derivatives of the cutoff are
uniformly bounded by the chain rule, as in~\eqref{eq:cutoff-derivatives}.
The $C^2$ bound for $J$ follows from~\eqref{eq:J}
and~\eqref{eq:rho-derivatives}, and that for $q$ from~\eqref{eq:q-bounds}.
The $C^2$ norms of $P,Q$ grow at most polynomially in $K$
by~\eqref{riccati} and~\eqref{eq:slope-bounds}, as do the $C^3$
norms of the spherical harmonics by~\eqref{eq:angular-C3}.
Applying the product rule to~\eqref{eq:XW} and using
\eqref{eq:ratio-derivatives}, we obtain, for some fixed $N$,
\begin{equation}\label{eq:XW-bounds}
 \begin{aligned}
 \|X\|_{C^2}&\leq CK^N,\\
 \bigl\|X-(P F_{i,k}\partial_t+\nabla_\ast F_{i,k})\bigr\|_{C^2}
       +\|W\|_{C^2}
 &\leq CK^N e^{-b_0K\ell}.
 \end{aligned}
\end{equation}
For $\ell\geq1$ we can absorb the polynomial factor $K^N$
by halving the decay rate, since
\[
 K^N e^{-b_0K\ell/2}
 \leq\sup_{\kappa\geq1} \kappa^N e^{-b_0\kappa/2}<\infty.
\]
Thus the error in~\eqref{eq:XW-bounds} tends to zero
uniformly in $K$ as $\ell\to\infty$. By~\eqref{eq:X-leading}
and the triangle inequality, $|X|\geq c'>0$ for all
sufficiently large $\ell$, independently of the degrees.

\medskip
\noindent\textit{Construction of the symmetric correction.}
With $(v\otimes w)z=\langle w,z\rangle v$, put
\begin{equation}\label{eq:S}
 S=\frac{W\otimes X+X\otimes W}{|X|^2}
   -\frac{\langle W,X\rangle}{|X|^4}X\otimes X.
\end{equation}
This matrix is symmetric, and direct multiplication gives
\[
 SX=W+\frac{\langle W,X\rangle}{|X|^2}X
      -\frac{\langle W,X\rangle}{|X|^2}X=W.
\]
Every term obtained by differentiating~\eqref{eq:S} up to twice
contains $W$ or one of its derivatives. The denominators stay
bounded away from zero and the remaining factors grow at most
polynomially in $K$. Applying~\eqref{eq:XW-bounds} and absorbing
the polynomial as above, with $N$ increased if necessary and
$b_1=b_0/2$, we obtain
\begin{equation}\label{eq:S-bound}
 \|S\|_{C^2}\leq CK^N e^{-b_0K\ell}
              \leq C'e^{-b_1K\ell}
 \qquad(\ell\text{ sufficiently large}).
\end{equation}

On the second cutoff interval we divide~\eqref{eq:second-correction}
by $Z$ and repeat the argument with $Y,Z$, $P,Q$ and the two
spherical harmonics interchanged, replacing $\eta$ by $\zeta$.
Now $Y/Z$ supplies the exponential factor in~\eqref{ratios},
giving the same bound~\eqref{eq:S-bound}. Near the endpoints
of each cutoff interval the cutoff is constant, so $W=0$ and
hence $S=0$. Extending $S$ by zero gives a smooth correction
on the whole transfer interval. In particular, we need no lower
bound on $|\nabla_\ast u|$ near the crossing.

\medskip
\noindent\textit{Recovery of the metric.}
By~\eqref{eq:rho-bounds}, the eigenvalues of $B_0$
in~\eqref{eq:B0} lie in a fixed compact subinterval of $(0,\infty)$.
For sufficiently large $\ell$, \eqref{eq:S-bound} gives the same
conclusion for $B=B_0+S$. By~\eqref{eq:cancel},
\[
 \diver_\ast(e^{3t}B\nabla_\ast u)
 =\diver_\ast(e^{3t}B_0\nabla_\ast u)
  +\diver_\ast(e^{3t}S\nabla_\ast u)=0.
\]
By~\eqref{density}, the metric $g$ recovered from~\eqref{eq:recover}
makes $u$ harmonic and agrees with $\gbar$ outside the two
cutoff intervals. The formula~\eqref{eq:B0} and the bounds
on the derivatives in~\eqref{eq:rho-derivatives} give a uniform
$C^2$ bound for $B_0$. Since the map $B\mapsto(\det B)^{1/3}B^{-1}$
is smooth on the positive definite matrices, the chain rule
and~\eqref{eq:S-bound} give
\begin{equation}\label{metricbound}
 \|H-H_0\|_{C^2(g_\ast)}
 \leq C\|S\|_{C^2(g_\ast)}\leq C'e^{-b_1K\ell}.
\end{equation}

\section{Putting the transfers together}

\subsection{One choice of times for all degrees}\label{sec:times}
For a single constant $T>0$ to be chosen below and each $m\ge2$, set
\begin{equation}\label{times}
 T_m=8^m T,\qquad \ell_m=T_m^{7/8}.
\end{equation}
Starting at $T_m$, we perform the successive transfers
\begin{equation}\label{eq:chain}
 1\longrightarrow2\longrightarrow\cdots\longrightarrow m
 \longrightarrow m-1\longrightarrow\cdots\longrightarrow1.
\end{equation}
There are $m-1$ steps in each direction, each of length $\ell_m$,
so the $m$th chain occupies the interval
\begin{equation}\label{eq:chain-interval}
 [T_m,T_m+2(m-1)\ell_m].
\end{equation}
We want every chain to end by $2T_m$. By~\eqref{times}, this
amounts to requiring
\[
 \sup_{m\ge2}\frac{2(m-1)\ell_m}{T_m}
 =T^{-1/8}\sup_{m\ge2}2(m-1)8^{-m/8}\le1.
\]
The ratio of consecutive terms in the last supremum is
\[
 \frac{2m8^{-(m+1)/8}}{2(m-1)8^{-m/8}}
 =\frac{m}{m-1}8^{-1/8}.
\]
Since $m/(m-1)$ decreases and $5/4<8^{1/8}<4/3$, this ratio
exceeds one for $2\le m\le4$ and is less than one for $m\ge5$.
The maximum is attained at $m=5$ and equals
$8\cdot8^{-5/8}=8^{3/8}$. Thus
\begin{equation}\label{eq:chain-fit}
 \sup_{m\ge2}\frac{2(m-1)\ell_m}{T_m}
 =\left(\frac{512}{T}\right)^{1/8}\le1
 \qquad\text{for }T\ge512.
\end{equation}
Since $T_{m+1}=8T_m$, consecutive chains are separated by a gap
of length at least $6T_m$ on which only the degree-one mode
is present.

\medskip
\noindent\textit{The choice of $h$.}
For an explicit choice of the function $\phi$ in~\eqref{eq:sign},
take $\chi(s)=e^{-1/s}$ for $s>0$ and $\chi(s)=0$ otherwise. Set
\begin{equation}\label{eq:shape}
 \Theta(s)=\frac{\chi(s)}{\chi(s)+\chi(1-s)},\qquad
 \phi(\widehat t)=\Theta(8\widehat t-1)\Theta(7-8\widehat t).
\end{equation}
Then $\phi=1$ on $[1/4,3/4]$ and $\phi=0$ outside $(1/8,7/8)$.
For the cutoff in~\eqref{eq:cutoffs} we can take
$\eta(\widehat t)=\Theta(24\widehat t-17/2)$.

Number the transfers in~\eqref{eq:chain} from $j=0$ to $j=2m-3$.
For the $j$th transfer we take $s_0=T_m+j\ell_m$ and $\ell=\ell_m$
in~\eqref{eq:transfer-time}. On $[T_m+j\ell_m,T_m+(j+1)\ell_m]$,
the normalized time and the choice of sign in~\eqref{eq:sign} give
\begin{equation}\label{profile}
 \widehat t=\frac{t-T_m-j\ell_m}{\ell_m},\qquad
 h(t)=(-1)^{j+1}\phi(\widehat t).
\end{equation}
The first mode is on the second sphere, so~\eqref{eq:sign}
gives $h=-\phi(\widehat t)$ for $j=0$. Each transfer changes
the sphere carrying the mode, which accounts for the alternating
signs. Set $h=0$ before the first chain and between chains.
Since $\phi$ vanishes near both endpoints of $[0,1]$, the
resulting function $h$ is smooth.

On the $m$th chain, $t\le2T_m$ by~\eqref{eq:chain-fit}.
Using $\ell_m=T_m^{7/8}$ in~\eqref{eq:h-derivatives} gives
\[
 |\dot h|\le 2^{7/8}\|\phi'\|_\infty t^{-7/8},\qquad
 |\ddot h|\le 2^{7/4}\|\phi''\|_\infty t^{-7/4}.
\]
Thus the constant $C_*$ in~\eqref{slow} depends only on $\phi$.
With $C_*$ fixed, choose $T_0$ large enough for~\eqref{margin},
\eqref{eq:q-bounds} and the comparison of the radii in
Section~\ref{sec:transfer}.
We require $T\ge512$ and $T_2=64T>T_0$, leaving room to increase
$T$ in Section~\ref{sec:curvature}.

\medskip
\noindent\textit{Joining the transfers.}
Before the first chain, we use the regular solution $y$
of~\eqref{eq:initial-y} in Section~\ref{sec:modes}, with $y(0)=1$ and $y'(0)=0$.
Since $F_{2,1}=\cos\theta_2$ by~\eqref{eq:spherical-mode}, we set
\begin{equation}\label{eq:first-mode}
 u=y(r)F_{2,1}=y(r)\cos\theta_2,\qquad 0\leq r\leq e^{T_2}.
\end{equation}
For $r>0$, this is precisely $Y_{2,1}(t)F_{2,1}$ with
$Y_{2,1}(t)=y(e^t)$ as in~\eqref{eq:Y21}.
For example, in the chain with $m=3$ the successive pairs
$(\text{sphere},\text{degree})$ are
\[
 (2,1)\longrightarrow(1,2)\longrightarrow(2,3)
       \longrightarrow(1,2)\longrightarrow(2,1).
\]
In particular, the step from degree three to degree two takes place
on $[T_3+2\ell_3,T_3+3\ell_3]$. On each transfer we use~\eqref{mix}
with the normalized time in~\eqref{profile}. We normalize the new
radial amplitude by~\eqref{eq:crossing} and keep this multiplier
when the next transfer begins. By~\eqref{eq:pieces}, the same
mode with the same multiplier then occurs on both sides of the join.
After $2(m-1)$ switches we are back on the second sphere at degree one.
We continue the resulting multiple of $Y_{2,1}F_{2,1}$ until the
next chain begins.

The metric corrections are supported inside the cutoff intervals
and vanish near the ends of each transfer. Thus the metrics and
functions agree on neighbourhoods of the joins. Since $T_m\to\infty$,
only finitely many transfers meet any compact set. This gives a
smooth metric $g$ and a smooth function $u$ with $\Delta_g u=0$
once $T$ is large enough for the estimates of
Section~\ref{sec:transfer} to hold.

\medskip
\noindent\textit{Total contribution of the chains.}
By~\eqref{eq:chain} and~\eqref{eq:chain-interval}, the degree on
the $m$th chain is at most $m$ and the chain has length $2(m-1)\ell_m$.
Since $T_{m+1}=8T_m$ and $\ell_m=T_m^{7/8}$ by~\eqref{times},
the integral up to time $t$ of the larger degree in each transfer,
taken only over the chains, is bounded by
\begin{equation}\label{budget}
 \sum_{T_m\le t}2m^2 T_m^{7/8}
 \le C(\log t)^2 t^{7/8}=o(t).
\end{equation}
Indeed, $T_m\le t$ implies $m\le C\log t$, and the powers
$T_m^{7/8}$ form a geometric progression whose last term in
the sum is at most $t^{7/8}$.

\subsection{Curvature and completeness}\label{sec:curvature}

With $H_0$ and $H$ as in~\eqref{eq:H0} and~\eqref{eq:H},
consider, for large $\tau$, the rescaled metrics
\begin{equation}\label{eq:rescaling}
 g_\tau=e^{-2\tau}g=e^{2(t-\tau)}H,\qquad
 \gbar_\tau=e^{-2\tau}\gbar=e^{2(t-\tau)}H_0
\end{equation}
on the cylinder $|t-\tau|\le1$. There the factor $e^{2(t-\tau)}$
lies between $e^{-2}$ and $e^2$, and its first two derivatives
are bounded independently of $\tau$. Thus~\eqref{eq:H0-bounds},
\eqref{eq:rho-derivatives} and~\eqref{metricbound} imply that both
metrics are uniformly equivalent to $g_\ast$ and uniformly bounded
in $C^2(g_\ast)$, with constants independent of $\tau$.

Constant rescaling leaves the Ricci tensor unchanged as a bilinear
form. Its components depend smoothly on the metric, its inverse
and its first two derivatives. The uniform bounds above allow us
to apply the mean value theorem to this dependence. Since
$g_\tau-\gbar_\tau=e^{2(t-\tau)}(H-H_0)$, the product rule gives,
at each point with $t=\tau$,
\[
 |\Ric_g-\Ric_{\gbar}|_{g_\ast}
 =|\Ric_{g_\tau}-\Ric_{\gbar_\tau}|_{g_\ast}
 \le C\sum_{j=0}^2
 |\nabla_\ast^j(H-H_0)|_{g_\ast}.
\]
The constant $C$ is independent of $\tau$ and of the degrees
of the spherical harmonics.
With $K$ as in~\eqref{eq:degrees} and $\ell_m$ as in~\eqref{times}, the estimate~\eqref{metricbound} gives, on each cutoff interval
of the $m$th chain,
\begin{equation}\label{eq:ric-error}
 |\Ric_g-\Ric_{\gbar}|_{g_\ast}
 \le Ce^{-b_1K\ell_m}
 \le Ce^{-b_1T_m^{7/8}}.
\end{equation}

We now fix $T$ large enough that every $\ell_m$ satisfies the length
condition~\eqref{eq:length} used in~\eqref{ratios} and that the estimate
\eqref{metricbound} of Section~\ref{sec:transfer} holds on every transfer.
We also require
\begin{equation}\label{small}
 Ce^{-b_1s^{7/8}}<\tfrac12 c(2s)^{-3/2}
 \qquad\text{for every }s\ge64T,
\end{equation}
where $c$ is the constant in~\eqref{margin}.
Such a choice is possible since
$s^{3/2}e^{-b_1s^{7/8}}\to0$.
All estimates are uniform in the degrees and in the
multipliers of the radial solutions.

By~\eqref{times} and~\eqref{eq:chain-fit}, $T_m\ge64T$ and
$T_m\le t\le2T_m$ on the $m$th chain. Applying~\eqref{small}
with $s=T_m$ in~\eqref{eq:ric-error} and using~\eqref{margin}, we obtain
\[
 \Ric_g
 \ge\left(ct^{-3/2}-\tfrac12 c(2T_m)^{-3/2}\right)g_\ast
 \ge\tfrac12 ct^{-3/2}g_\ast.
\]
Elsewhere $g=\gbar$, so $\Ric_g>0$ throughout $M$.

The same rescaling argument gives quadratic curvature decay.
Indeed, the uniform $C^2$ bounds and ellipticity of $g_\tau$ in~\eqref{eq:rescaling}
imply that $|\mathrm{Rm}_{g_\tau}|_{g_\tau}\le C$.
Scaling back at $t=\tau$, we obtain
\begin{equation}\label{eq:decay}
 |\mathrm{Rm}_g|_g
 =e^{-2\tau}|\mathrm{Rm}_{g_\tau}|_{g_\tau}
 \le Cr^{-2}.
\end{equation}

By~\eqref{eq:H0-bounds} and~\eqref{metricbound}, the relative metric error tends
uniformly to zero at infinity. Thus, given $0<\varepsilon<1$,
there exists $r_0$ such that
\begin{equation}\label{eq:relative}
 (1-\varepsilon)^2\gbar\le g\le(1+\varepsilon)^2\gbar
 \qquad(r\ge r_0).
\end{equation}
Since $\gbar$ has radial part $\mathrm d r^2$ by~\eqref{eq:warped}, every escaping
curve has infinite length, and hence $g$ is complete.

Fix $p$ on the equator of the core sphere. Then $\cos\theta_2=0$
at $p$, so~\eqref{eq:first-mode} gives $u(p)=0$.
Every curve from $p$ to a point $x$ of radius $r>r_0$ must
cross $\{r=r_0\}$. Conversely, we can reach the point of this
compact hypersurface with the same angular coordinates as $x$
at uniformly bounded cost and then follow a radial segment.
By~\eqref{eq:relative} these two comparisons give
\[
 (1-\varepsilon)(r-r_0)\le d_g(p,x)
 \le(1+\varepsilon)r+O_\varepsilon(1).
\]
Letting $\varepsilon$ tend to zero gives
\begin{equation}\label{eq:distance}
 \lim_{r\to\infty}\frac{d_g(p,x)}{r}=1
 \qquad\text{uniformly in the angular variables}.
\end{equation}
Together with~\eqref{eq:decay} and smoothness on the compact core,
this gives
\[
 |\mathrm{Rm}_g|_g(x)
 \le C(1+d_g(p,x))^{-2}.
\]

Finally, by~\eqref{base} and~\eqref{eq:radii-product}, with $a$ as in~\eqref{eq:a-w},
\begin{equation}\label{eq:volume-factor}
 \frac{f_1^2f_2^2}{r^4}
 =\frac{F^2G^2}{r^4}\longrightarrow a^4.
\end{equation}
Since~\eqref{eq:relative} implies $\mathrm d V_g=(1+o(1))\,\mathrm d V_{\gbar}$,
integration yields
\[
 \operatorname{Vol}_g\{r<R\}
 =\frac{(4\pi)^2a^4}{5}R^5+o(R^5).
\]
By the uniform distance comparison~\eqref{eq:distance}, for each
$0<\varepsilon<1$ and all sufficiently large $R$,
\[
 \{r<R/(1+\varepsilon)\}\subseteq B_R(p)
 \subseteq\{r<R/(1-\varepsilon)\}.
\]
Dividing the corresponding volumes by $\omega_5 R^5$ and letting
first $R\to\infty$ and then $\varepsilon\to0$ gives the volume
ratio in~\eqref{eq:avr}. To compare the Green radius with the
coordinate $r$, we write
\[
 \frac{b(x)}{r}
 =\frac{b(x)}{d_g(p,x)}\,\frac{d_g(p,x)}{r}.
\]
By~\eqref{eq:green-distance} with $n=5$ and~\eqref{eq:distance},
the two factors tend uniformly to $V_M^{1/3}$ and $1$,
respectively. Since $\omega_5=8\pi^2/15$, we obtain
\begin{equation}\label{basy}
 V_M=\frac{(4\pi)^2a^4}{5\omega_5}=6a^4>0,
 \qquad
 \lim_{r\to\infty}\frac{b}{r}=V_M^{1/3}=:\beta.
\end{equation}

\section{Growth and frequency}

\subsection{A well-defined growth order}

Each chain in~\eqref{eq:chain} begins and ends with a mode of degree
one on the second sphere. Its amplitude, however, may have increased
considerably during the chain. To determine the growth order of $u$,
we estimate the growth accumulated along the chains and in the gaps
between them separately.

Recall from the Introduction that
\begin{equation}\label{eq:U}
 U(R)=\max_{r=R}|u|
\end{equation}
is the maximum of $|u|$ on the coordinate hypersurface $\{r=R\}$.
Since $t=\log r$, a power $r^\alpha$ becomes $e^{\alpha t}$. Our aim
is to show that
\[
 \log U(e^t)=\alpha t+o(t)
\]
for some finite $\alpha$.

Consider first a single transfer. By~\eqref{mix},
\[
 u=\zeta(\widehat t)Y(t)F_{i,k}
   +\eta(\widehat t)Z(t)F_{j,k'}.
\]
Both spherical harmonics have absolute value at most one
by~\eqref{zonal}, and both equal one at the pair of north poles
by~\eqref{eq:spherical-mode}. Since the two coefficients are
nonnegative, we have the exact identity
\[
 U(e^t)=\zeta(\widehat t)Y(t)+\eta(\widehat t)Z(t).
\]
To estimate the growth of this sum, we follow its larger summand.
The sum is at most twice that summand, and the cutoff multiplying
the larger amplitude is always one. This allows us to estimate
its logarithmic derivative directly by~\eqref{riccati}.

Indeed, at the midpoint $t_*$ of the transfer
in~\eqref{eq:transfer-time}, both cutoffs equal one and
$Y(t_*)=Z(t_*)$ by~\eqref{eq:crossing}. Wherever both modes are
present, $Z/Y$ is increasing by~\eqref{ratios}, so $Y>Z$ before
the crossing and $Z>Y$ afterwards. By~\eqref{eq:cutoffs}
and~\eqref{eq:pieces}, $\zeta=1$ on the first half of the
transfer and $\eta=1$ on the second.

We denote the larger summand by $A(t)$ and the degree of its
spherical harmonic by $k(t)$. On each transfer interval
in~\eqref{profile} this gives
\begin{equation}\label{eq:selected}
 (A(t),k(t))=
 \begin{cases}
  (Y(t),k),& t\leq t_*,\\
  (Z(t),k'),& t>t_*.
 \end{cases}
\end{equation}
At the crossing $U(e^{t_*})=2A(t_*)$. Before the first chain
and between consecutive chains, only the degree-one mode on the
second sphere is present. There $k(t)=1$ and $A(t)=U(e^t)$ is a
positive multiple of $Y_{2,1}(t)$ from~\eqref{eq:Y21}.

The two amplitudes agree at each crossing, and adjacent transfer
intervals share the same mode and multiplier at their common endpoint.
Thus $A$ is positive, continuous and piecewise smooth, even though
$k(t)$ jumps at each crossing. Combining the comparison above
with~\eqref{riccati} on each piece gives
\begin{equation}\label{amplitude}
 A(t)\le U(e^t)\le2A(t),\qquad
 ck(t)\le\partial_t\log A(t)\le Ck(t)\quad\text{a.e. on the end}.
\end{equation}
The first estimate gives
\[
 0\le\log U(e^t)-\log A(t)\le\log 2.
\]
Since we compare the functions at time $t$, the error does not
accumulate over successive transfers. The second estimate gives,
for $T_0\le v<w$,
\[
 \log A(w)-\log A(v)
 =\int_v^w\partial_t\log A(t)\dd t
 \le C\int_v^w k(t)\dd t.
\]
Summing over the portions of the chains up to time $t$ and
using~\eqref{budget}, we find that their total contribution
to $\log A(t)$ is $o(t)$.

\begin{figure}[htbp]
\centering
\includegraphics[width=.93\linewidth]{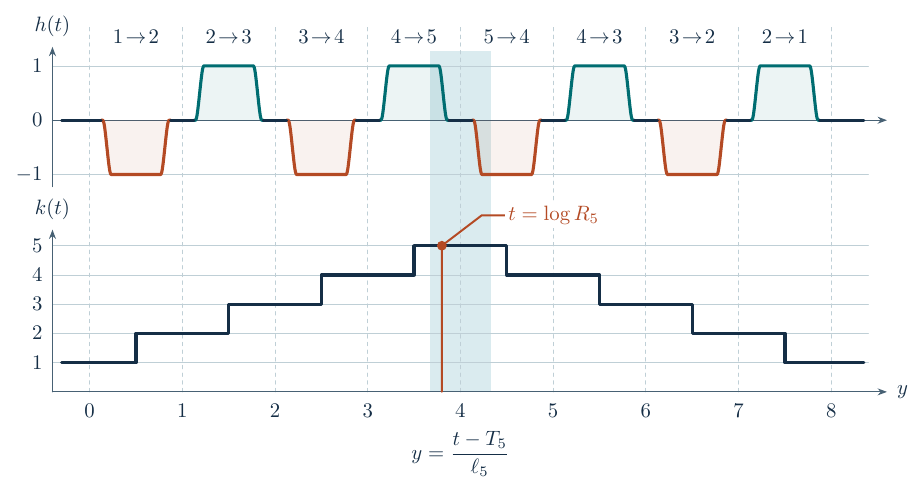}
\caption[The chain of transfers for $m=5$]{The profile $h(t)$
in~\eqref{profile} and the degree $k(t)$ in~\eqref{eq:selected}
for the chain with $m=5$. Each arrow indicates one transfer.
Only the degree-five mode is present in the shaded interval.
The vertical line marks $t=\log R_5$, with $R_5$ as in~\eqref{eq:Rm}.}
\label{fig:chain}
\end{figure}

Figure~\ref{fig:chain} shows $k(t)$ along the chain with $m=5$.
On transfer $j$ the horizontal coordinate is
$(t-T_5)/\ell_5=j+\widehat t$.

It remains to determine the growth of the degree-one mode in the
gaps. There $h=0$, so $\rho_2=G/r\to a$ by~\eqref{base}
and~\eqref{radii}, with $a=1/20$ as in~\eqref{eq:a-w}.
Since $q\to3$ by~\eqref{eq:q-limit} and
$\Lambda_{2,1}=2/\rho_2^2\to2/a^2$, the limiting equation
in~\eqref{rad} is
\[
 \ddot Y+3\dot Y=\frac{2}{a^2}Y.
\]
Its growing solution $Y(t)=e^{\alpha t}$ suggests the exponent
\begin{equation}\label{eq:alpha}
 \alpha(\alpha+3)=2/a^2,\qquad
 \alpha=\frac{\sqrt{3209}-3}{2}\approx26.824.
\end{equation}
To quantify the deviation of the logarithmic growth rate
$P=\partial_t\log A$ from $\alpha$, we subtract the equation
for $\alpha$ from~\eqref{riccati}. On each gap we obtain
\begin{equation}\label{eq:growth-ode}
 \partial_t(P-\alpha)+(P+\alpha+q)(P-\alpha)
 =\Lambda_{2,1}-2/a^2+(3-q)\alpha=:f(t).
\end{equation}
The limits above give $f(t)\to0$ along the gaps.
Multiplying~\eqref{eq:growth-ode} by $\operatorname{sgn}(P-\alpha)$
and using $P+\alpha+q\ge2$ by~\eqref{eq:q-bounds} and~\eqref{riccati},
we obtain
\[
 \partial_t|P-\alpha|+2|P-\alpha|\le |f(t)|
\]
almost everywhere on each gap. Integrating over any interval
$[v,w]$ in a gap and dropping the nonnegative term $|P(w)-\alpha|$
gives
\[
 \int_v^w|P-\alpha|\dd t
 \le \tfrac12|P(v)-\alpha|
 +\tfrac12\int_v^w|f(t)|\dd t .
\]
By~\eqref{times}, there are $O(\log t)$ gaps up to time $t$.
Since~\eqref{riccati} with $k=1$ bounds $P$ on each gap, the
endpoint terms sum to $O(\log t)$. The integrals of $|f|$ sum
to $o(t)$ because $f$ tends to zero along the gaps. On the chains,
$|\partial_t\log A-\alpha|\le Ck(t)$ by~\eqref{amplitude}, and
the integral of $k(t)$ is $o(t)$ by~\eqref{budget}. Combining
these estimates gives
\[
 \left|\log A(t)-\log A(T_0)-\alpha(t-T_0)\right|
 \le \int_{T_0}^t|\partial_s\log A(s)-\alpha|\dd s=o(t).
\]
Thus $\log A(t)=\alpha t+o(t)$, and the comparison
in~\eqref{amplitude} yields
\begin{equation}\label{growth}
 \lim_{R\to\infty}\frac{\log U(R)}{\log R}=\alpha .
\end{equation}
The maximum principle applied to $u$ and $-u$ gives
$U(R)=\max_{r\le R}|u|$. By~\eqref{eq:distance}, for all large $R$,
\[
 U(R/2)\le\sup_{B_R(p)}|u|\le U(2R).
\]
Both bounds have order $\alpha$ by~\eqref{growth}, so the same
limit holds on geodesic balls. In particular, every $d>\alpha$
gives a polynomial bound of the form~\eqref{eq:poly}, and every
admissible exponent $d$ satisfies $d\ge\alpha$.

\subsection{A boundary integral at a single radius}

The coordinate hypersurfaces $\{r=R\}$ need not be level sets of
the Green radius $b$ in~\eqref{eq:green-radius}. To pass from the
growth of $U$ to a bound for the frequency, we first compute the
energy inside a coordinate hypersurface and then use~\eqref{basy}
to compare it with $D$ in~\eqref{def}.

\begin{proof}[Proof of Theorem~\ref{thm}]
Section~\ref{sec:curvature} establishes the geometric assertions,
and~\eqref{growth} gives the growth order. It remains to prove
that the frequency is unbounded. We choose
an annulus $R_m\le r\le2R_m$ on which only the degree-$m$ mode
is present. With $T_m$ and $\ell_m$ as in~\eqref{times}, set
\begin{equation}\label{eq:Rm}
 \log R_m=T_m+\left(m-2+\frac45\right)\ell_m.
\end{equation}
Write $R=R_m$. By~\eqref{profile}, the radius $R$ corresponds to
$j=m-2$ and $\widehat t=4/5$ in the transfer from degree $m-1$
to degree $m$ in~\eqref{eq:chain}. By~\eqref{eq:pieces}, both cutoffs
are constant for $\widehat t\ge2/3$. The remaining
time $\ell_m/5$ after $\log R$ exceeds $\log 2$ for large $m$,
so the entire annulus lies in this part of the transfer.
Hence $g=\gbar$ and~\eqref{mix} reduces to $u=A(\log r)F_{i,m}$
there. By~\eqref{zonal} and~\eqref{eq:U}, $U(r)=A(\log r)$.
Integrating~\eqref{amplitude} from $\log R$ to $\log(2R)$
with $k(t)=m$ gives
\begin{equation}\label{eq:doubling}
 U(2R)\ge 2^{cm}U(R).
\end{equation}

At $\rho=2R$, the outward unit normal is $\partial_r$ and
the induced area element is
\[
 \dd A_g=f_1(\rho)^2f_2(\rho)^2\dd A_1\dd A_2,
\]
where $\dd A_i$ denotes the area element of the $i$th unit sphere.
By the chain rule,
\[
 \partial_r u=\frac{1}{r}\dot A(\log r)F_{i,m}.
\]
Writing $P=\dot A/A$ at $t=\log\rho$ as in~\eqref{riccati}, we have
\[
 u\,\partial_r u
 =\frac{A(\log\rho)\dot A(\log\rho)}{\rho}F_{i,m}^2
 =\frac{P}{\rho}U(\rho)^2F_{i,m}^2
 \qquad\text{on }\{r=\rho\}.
\]
Since $F_{i,m}$ depends only on the $i$th sphere, Fubini's
theorem and~\eqref{zonal} give, for $j\ne i$,
\[
 \begin{aligned}
 \int_{\Sph^2\times\Sph^2}F_{i,m}^2\dd A_1\dd A_2
 &=\left(\int_{\Sph^2}F_{i,m}^2\dd A_i\right)
   \left(\int_{\Sph^2}1\dd A_j\right)\\
 &=\frac{4\pi}{2m+1}\cdot4\pi
 =\frac{(4\pi)^2}{2m+1}.
 \end{aligned}
\]
The core lies in the interior of $\{r<\rho\}$ and contributes
no boundary term. Green's first identity as in~\eqref{eq:green-first}
therefore gives
\begin{equation}\label{boundary}
 \begin{aligned}
 \int_{r<\rho}|\nabla u|^2\dd V_g
 &=\int_{r=\rho}u\,\partial_r u\dd A_g\\
 &=\frac{P}{\rho}U(\rho)^2f_1(\rho)^2f_2(\rho)^2
   \int_{\Sph^2\times\Sph^2}F_{i,m}^2\dd A_1\dd A_2\\
 &=\frac{(4\pi)^2f_1(\rho)^2f_2(\rho)^2}{\rho}
   \frac{P}{2m+1}U(\rho)^2\\
 &\geq cR^3U(2R)^2.
 \end{aligned}
\end{equation}
For the last inequality we used $\rho=2R$ and the bounds
\[
 \frac{P}{2m+1}\ge\frac{cm}{2m+1}\ge\frac c3,\qquad
 \frac{f_1(\rho)^2f_2(\rho)^2}{\rho}\ge c\rho^3,
\]
which follow from~\eqref{riccati} and~\eqref{eq:volume-factor}
for all sufficiently large $m$.

With $\beta$ as in~\eqref{basy}, set $s=\beta R/2$ and $v=4\beta R$.
Outside a fixed compact set, $\tfrac34\beta r\le b\le\tfrac32\beta r$.
There $b>s$ if $r\ge R$ and $b<v$ if $r\le2R$.
Since $b$ and $r$ are bounded on the compact set, for all large $R$
we have
\begin{equation}\label{eq:inclusions}
 \{b=s\}\subset\{r<R\},\qquad
 \{r\le2R\}\subset\{b<v\}.
\end{equation}
By the first inclusion in~\eqref{eq:inclusions}, the maximum principle bounds $|u|$ by
$U(R)$ on $\{b=s\}$. The flux identity~\eqref{flux} then gives
$I(s)\le5\omega_5U(R)^2$. By the second inclusion,
\eqref{inc}, \eqref{def} and~\eqref{boundary},
\[
 I(2v)\ge c_5D(v)\ge c_5 v^{-3}\int_{r<2R}|\nabla u|^2\dd V_g
 \ge c\,U(2R)^2.
\]
Since $2v/s=16$, the identity~\eqref{dub} and the doubling
estimate~\eqref{eq:doubling} yield
\[
 2\log(16)\max_{[s,2v]}\F
 \ \ge\ \log\frac{I(2v)}{I(s)}
 \ \ge\ 2cm\log 2-O(1).
\]
Hence $\max_{[s,2v]}\F\ge c'm$ for all sufficiently large $m$.
By continuity of $\F$ and density of the regular values of $b$,
we may choose a regular value $s_m\in[s,2v]$ with $\F(s_m)\ge c'm/2$.
Since $s_m\ge\beta R_m/2\to\infty$ by~\eqref{eq:Rm}, this proves
the theorem.
\end{proof}

\subsection{The tangent cones at infinity}

We now show that the manifold has a continuum of nonisometric
tangent cones at infinity. We also determine a range of degrees of
homogeneity attained by harmonic functions on these cones.

\medskip
\noindent\textit{The limiting metrics.}
Fix $\tau\in[-1,1]$. By~\eqref{profile} and~\eqref{eq:shape},
$h$ takes every value in $[-1,1]$ during each chain. For the
rescalings in~\eqref{eq:blowdown}, we can therefore choose a
sequence $R_j\to\infty$ with
\[
 h(\log R_j)=\tau.
\]
In the rescaled radial variable $\sigma=r/R_j$ we have
\[
 r=R_j\sigma,\qquad
 \mathrm dr=R_j\mathrm d\sigma,\qquad
 t=\log R_j+\log\sigma.
\]
Hence the background metric~\eqref{eq:warped} satisfies
\[
 \begin{aligned}
 R_j^{-2}\gbar
 &=R_j^{-2}\bigl(
 \mathrm dr^2+f_1(r)^2g_1+f_2(r)^2g_2\bigr)\\
 &=\mathrm d\sigma^2
 +\left(\frac{f_1(R_j\sigma)}{R_j}\right)^2g_1
 +\left(\frac{f_2(R_j\sigma)}{R_j}\right)^2g_2.
 \end{aligned}
\]
We determine the limits of the two rescaled radii on a fixed annulus
$\delta\le\sigma\le L$, where $0<\delta<L<\infty$. By~\eqref{radii},
\[
 \begin{aligned}
 \frac{f_1(R_j\sigma)}{R_j}
 &=\sigma\frac{F(R_j\sigma)}{R_j\sigma}
 e^{h(\log R_j+\log\sigma)},\\
 \frac{f_2(R_j\sigma)}{R_j}
 &=\sigma\frac{G(R_j\sigma)}{R_j\sigma}
 e^{-h(\log R_j+\log\sigma)}.
 \end{aligned}
\]
Since $R_j\sigma\ge\delta R_j\to\infty$, the limits $F(r)/r\to a$
and $G(r)/r\to a$ from~\eqref{base} give
\[
 \frac{F(R_j\sigma)}{R_j\sigma}\longrightarrow a,\qquad
 \frac{G(R_j\sigma)}{R_j\sigma}\longrightarrow a
\]
uniformly on the annulus.

The choice of $R_j$ fixes the value of $h$ at $\sigma=1$.
To control the exponential factors throughout the annulus, we use
the slow variation of $h$ in~\eqref{slow}. Set
\[
 M_{\delta,L}=\max\{|\log\delta|,|\log L|\}.
\]
Since $|\log\sigma|\le M_{\delta,L}$, the mean value theorem gives,
for all sufficiently large $j$,
\[
 \begin{aligned}
 |h(\log R_j+\log\sigma)-\tau|
 &= |h(\log R_j+\log\sigma)-h(\log R_j)|\\
 &\le |\log\sigma|
 \sup_{|s-\log R_j|\le M_{\delta,L}}|\dot h(s)|\\
 &\le C_*M_{\delta,L}
 (\log R_j-M_{\delta,L})^{-7/8}\longrightarrow0.
 \end{aligned}
\]
Thus $h(\log R_j+\log\sigma)\to\tau$ uniformly, and
\[
 \frac{f_1(R_j\sigma)}{R_j}\longrightarrow a\sigma e^\tau,
 \qquad
 \frac{f_2(R_j\sigma)}{R_j}\longrightarrow a\sigma e^{-\tau}.
\]
Substitution into the rescaled background metric yields
\[
 R_j^{-2}\gbar\longrightarrow
 \mathrm d\sigma^2+
 \sigma^2a^2\bigl(e^{2\tau}g_1+e^{-2\tau}g_2\bigr).
\]

The metric correction leaves this limit unchanged. For any
$0<\varepsilon<1$ and all sufficiently large $j$, the entire
annulus lies in the region $r\ge r_0$ of~\eqref{eq:relative}.
After rescaling, that comparison reads
\[
 (1-\varepsilon)^2R_j^{-2}\gbar
 \le R_j^{-2}g
 \le (1+\varepsilon)^2R_j^{-2}\gbar.
\]
Letting $j\to\infty$ and then $\varepsilon\to0$ gives
\begin{equation}\label{eq:limiting-cone}
 R_j^{-2}g\longrightarrow
 \mathrm d\sigma^2+
 \sigma^2a^2\bigl(e^{2\tau}g_1+e^{-2\tau}g_2\bigr)
\end{equation}
uniformly on every compact annulus $0<\delta\le\sigma\le L<\infty$.

\medskip
\noindent\textit{Convergence at the vertex.}
It remains to control distances near $\sigma=0$. By~\eqref{eq:distance},
$d_g(p,x)/r(x)\to1$ as $r(x)\to\infty$. In particular, there is
a constant $C$ such that $d_g(p,x)\le2r(x)+C$ for all $x\in M$.
For $r(x),r(y)\le\delta R_j$, the triangle inequality gives
\[
 d_g(x,y)\le d_g(x,p)+d_g(p,y)
 \le 2r(x)+2r(y)+2C\le4\delta R_j+2C.
\]
Dividing distances by $R_j$, we obtain
\[
 \operatorname{diam}_{R_j^{-2}g}\{r\le\delta R_j\}
 \le4\delta+\frac{2C}{R_j}.
\]
In the limiting cone, $\{\sigma\le\delta\}$ has diameter at most
$2\delta$ since any two points there can be joined through the vertex.

Identify the points with $\sigma>0$ by their radial and angular
coordinates and map the core sphere to the vertex. For fixed $L>0$,
\eqref{eq:distance} gives $R_j^{-1}d_g(p,x)=\sigma+o(1)$ uniformly
on $\{\sigma\le L\}$. Thus two points in this region can be joined
through $p$ at a cost of at most $2L+o(1)$ in the rescaled metric.
By the same distance comparison, a minimizing curve between them
stays in $\{\sigma\le4L\}$ for large $j$. The analogous assertion
holds on the cone.

On $\delta\le\sigma\le4L$, lengths in the two metrics agree up
to a factor tending uniformly to one by~\eqref{eq:limiting-cone}.
If a minimizing curve in either space meets $\{\sigma\le\delta\}$,
we replace the portion from its first to its last point in this
region by a path in the other space joining the corresponding
endpoints. By the diameter bounds, this costs at most
$O(\delta+R_j^{-1})$, including when an endpoint of the original
curve lies in the region. Comparing distances in both directions
and letting first $j\to\infty$ and then $\delta\to0$ gives
uniform convergence of distances on bounded regions. This proves
pointed Gromov--Hausdorff convergence to the cone
in~\eqref{eq:limiting-cone}.

\medskip
\noindent\textit{Nonuniqueness of the tangent cone.}
The \emph{link} of a cone with metric
$\mathrm d\sigma^2+\sigma^2g_{\mathrm{link}}$ is the cross-section
$\{\sigma=1\}$ with its induced metric $g_{\mathrm{link}}$.
A vertex-preserving isometry of cones restricts to an isometry
of their links. Setting $\sigma=1$ and $\mathrm d\sigma=0$
in~\eqref{eq:limiting-cone} gives the product
$\Sph^2\times\Sph^2$ with metric
\[
 g_{\mathrm{link}}=a^2e^{2\tau}g_1+a^2e^{-2\tau}g_2.
\]
We distinguish these metrics by their scalar curvature, the sum
of the Ricci eigenvalues. A two-dimensional sphere with metric
$R^2g_{\Sph^2}$ has sectional curvature $1/R^2$ and scalar
curvature $2/R^2$. The scalar curvatures of the factors add
under a Riemannian product, so
\[
 \operatorname{Scal}
 =\frac{2}{a^2e^{2\tau}}+\frac{2}{a^2e^{-2\tau}}
 =2a^{-2}(e^{2\tau}+e^{-2\tau}).
\]
As $\tau$ varies from $0$ to $1$, this quantity increases strictly
from $4a^{-2}$ to $2a^{-2}(e^2+e^{-2})$. Since isometries preserve
scalar curvature, this gives a continuum of pairwise nonisometric
tangent cones. Interchanging the spherical factors identifies the
links for $\tau$ and $-\tau$.

\medskip
\noindent\textit{Degrees of homogeneity on the tangent cones.}
The Laplace--Beltrami operator on the link is
\[
 \Delta_{\mathrm{link}}
 =a^{-2}e^{-2\tau}\Delta_{g_1}
 +a^{-2}e^{2\tau}\Delta_{g_2}.
\]
By~\eqref{zonal}, a spherical harmonic $F_{1,k}$ on the first
factor, extended constantly in the second variable, satisfies
\[
 -\Delta_{g_1}F_{1,k}=k(k+1)F_{1,k},\qquad
 \Delta_{g_2}F_{1,k}=0.
\]
Hence
\[
 -\Delta_{\mathrm{link}}F_{1,k}
 =a^{-2}e^{-2\tau}k(k+1)F_{1,k}.
\]
For fixed $k\ge1$, as $\tau$ ranges over $[-1,1]$ these eigenvalues
fill the interval
\[
 \left[
 \frac{k(k+1)}{a^2}e^{-2},
 \frac{k(k+1)}{a^2}e^2
 \right].
\]
Consecutive intervals overlap since
\[
 \frac{k(k+1)}{a^2}e^2
 \ge\frac{(k+1)(k+2)}{a^2}e^{-2}
 \qquad\Longleftrightarrow\qquad
 \frac{k+2}{k}\le e^4,
\]
and $(k+2)/k\le3<e^4$ for every $k\ge1$. Their union is therefore
\[
 \left[\frac{2e^{-2}}{a^2},\infty\right).
\]

By the cone calculation in~\eqref{eq:cone-degree} with $n=5$,
if $-\Delta_{\mathrm{link}}F=\lambda F$, then
\[
 \Delta_{\mathrm{cone}}(\sigma^\gamma F)
 =\sigma^{\gamma-2}
 \bigl(\gamma(\gamma+3)-\lambda\bigr)F.
\]
Thus $\sigma^\gamma F$ is harmonic away from the vertex precisely
when $\gamma(\gamma+3)=\lambda$. For $\gamma>0$ it then extends
by zero to a weakly harmonic function across the vertex. Indeed,
on $\{\sigma=\delta\}$ the normal derivative is $O(\delta^{\gamma-1})$
and the area is $O(\delta^4)$, so the boundary term in integration
by parts tends to zero.

Since $\gamma\mapsto\gamma(\gamma+3)$ is strictly increasing for
$\gamma\ge0$, every $\gamma\ge\gamma_0$ occurs as a degree of
homogeneity on at least one of the tangent cones, where $\gamma_0$
is the positive root of
\[
 \gamma_0(\gamma_0+3)=\frac{2e^{-2}}{a^2}.
\]
Comparing with $\alpha(\alpha+3)=2/a^2$ in~\eqref{eq:alpha}
gives $\gamma_0<\alpha$. Every admissible growth exponent $d$
in~\eqref{eq:poly} satisfies $d\ge\alpha$ by~\eqref{growth}, so
\[
 5d\ge5\alpha>\gamma_0.
\]
Thus for every such $d$ some tangent cone admits a homogeneous
harmonic function of degree $5d$. The spectral exclusion required
in~\cite[Theorem~5.5]{XuT} therefore fails in this example.

\section{Quantitative unique continuation}

The second question in~\cite{CM97c}, formulated
in~\cite[Conjecture~1.3(b)]{XuG}, asks whether a bound for
$\F$ on $[s,2s]$ controls its values at all smaller radii,
with a constant depending only on that bound, the dimension
and the volume ratio $V_M$ in~\eqref{eq:avr}.

Theorem~\ref{thm} already gives the second limit below for
every sequence $s_j\to\infty$. The point is to choose the
radii so that a single bound holds throughout each interval
$[s_j,2s_j]$.

\begin{corollary}\label{cor:frequency}
For $g,u,p$ as in Theorem~\ref{thm}, there are $d_0<\infty$ and $s_j\to\infty$ such that
\[
 \sup_{s_j\le v\le2s_j}\F(v)\le d_0,\qquad
 \sup_{0<v\le s_j}\F(v)\longrightarrow\infty.
\]
\end{corollary}
\begin{proof}
Fix a growth exponent $d$ in~\eqref{eq:poly}. By~\eqref{eq:poly-I},
$I(s)\le Cs^{2d}$ for all sufficiently large $s$. We claim that
there are arbitrarily large $s$ for which
\[
 I(4s)\le 4^{2d+1} I(s).
\]
Otherwise, for some $s_0>0$ and all $j\ge1$ we would have
$I(4^j s_0)>4^{j(2d+1)}I(s_0)$, contradicting the growth bound
since $I(s_0)>0$.

For any such $s$ and every $v\in[s,2s]$, \eqref{inc} and the
monotonicity of $I$ in~\eqref{Iprime} give
\[
 c_5 D(v)\le I(2v)-I(v)
 \le I(4s)-I(s)\le(4^{2d+1}-1)I(v).
\]
Here $c_5$ is the constant in~\eqref{inc} for $n=5$.
Dividing by $c_5 I(v)$ gives
$\F(v)\le d_0=(4^{2d+1}-1)/c_5$ by~\eqref{def}.
Choosing a sequence $s_j\to\infty$ of these radii proves the
first assertion. The second follows from Theorem~\ref{thm}.
\end{proof}

\clearpage
\section*{Acknowledgements}
David Kalaj gratefully acknowledges partial support from the Ministry
of Education, Science and Innovation of Montenegro through the grants
\emph{Mathematical Analysis, Optimization and Machine Learning} and
\emph{Complex-analytic and geometric techniques for non-Euclidean
machine learning: theory and applications}.

The authors acknowledge the use of OpenAI's ChatGPT in the
development of the mathematical ideas and the preparation
of this manuscript. In particular, ChatGPT contributed to
the construction of the counterexample, including the
mechanism for transferring dominance between spherical
harmonics of different degrees and the perturbation of
the metric required to restore harmonicity while preserving
positive Ricci curvature. It was also used to simplify
several arguments and improve the exposition.

All mathematical statements, proofs and references were
independently checked, revised and finalized by the authors,
who take full responsibility for the content of the paper.

\end{document}